\documentclass[11pt]{article}
\usepackage{amsmath,amssymb,amsthm}
\usepackage[a4paper,margin=2.7cm]{geometry}
\usepackage[colorlinks=true,linkcolor=blue,citecolor=blue,urlcolor=blue]{hyperref}

\newtheorem{theorem}{Theorem}[section]
\newtheorem{lemma}[theorem]{Lemma}

\newtheorem{corollary}[theorem]{Corollary}
\theoremstyle{definition}
\newtheorem{remark}[theorem]{Remark}
\newtheorem{fact}[theorem]{Fact}
\newtheorem{question}[theorem]{Question}

\newcommand{\RR}{\mathbb{R}}
\newcommand{\HH}{\mathbb{H}}
\newcommand{\ZZ}{\mathbb{Z}}

\newcommand{\PSL}{\operatorname{PSL}}
\newcommand{\PGL}{\operatorname{PGL}}
\newcommand{\Isom}{{\operatorname{Isom}}}
\newcommand{\Hom}{\operatorname{Hom}}

\newcommand{\Epi}{\operatorname{Epi}}
\newcommand{\Aut}{\operatorname{Aut}}
\newcommand{\Core}{\operatorname{Core}}
\newcommand{\Inn}{\operatorname{Inn}}
\newcommand{\Out}{\operatorname{Out}}
\newcommand{\Irr}{\operatorname{Irr}}
\newcommand{\N}{\mathrm{N}}
\newcommand{\C}{\mathrm{C}}

\newcommand{\V}{\mathrm{V}}
\newcommand{\E}{\mathrm{E}}

\newcommand{\Alt}{\mathrm{A}}
\newcommand{\Sym}{\mathrm{S}}

\newcommand{\cU}{\mathcal{U}}
\newcommand{\FF}{\mathfrak{F}}
\newcommand{\FFo}{\mathfrak{F}_{0}}
\newcommand{\Sfam}{\mathfrak{S}}
\newcommand{\cO}{\mathcal{O}}

\newcommand{\cK}{\mathcal{K}}
\newcommand{\cN}{\mathcal{N}}
\newcommand{\cT}{\mathcal{T}}
\newcommand{\cP}{\mathcal{P}}

\newcommand{\cH}{\mathcal{H}}

\newcommand{\cC}{\mathcal{C}}
\newcommand{\cE}{\mathcal{E}}
\newcommand{\Ker}{\mathrm{Ker}}
\newcommand{\norml}{\trianglelefteq}

\newcommand{\HypH}{Hypothesis~{\rm (\textbf{H})}}

\newcommand{\Gq}{{\Lambda}}

\newcommand{\Dx}{{\Delta^{*}}}

\newcommand{\tg}{{\tilde{g}}}
\newcommand{\gc}{{g^{\circ}}}

\newcommand{\tX}{{\tilde{X}}}
\newcommand{\tY}{{\tilde{Y}}}

\title{Riemann surfaces, hypermaps and graphs\\ of prescribed symmetry type}
\author{Primož Potočnik\\[1ex]
\small University of Ljubljana, Faculty of Mathematics and Physics, \\
\small Jadranska 19, SI-1000 Ljubljana, Slovenia;\\
\small also affiliated with Institute of Mathematics, Physics and Mechanics,\\
\small Jadranska 19, SI-1000 Ljubljana, Slovenia\\
\small \texttt{primoz.potocnik@fmf.uni-lj.si}}
\date{December 2026}

\begin{document}
\maketitle

\begin{abstract}
Let $G$ be a cocompact non-Euclidean crystallographic (NEC) group and let $K$ be a torsion-free subgroup of
finite index in $G$. We prove that $K$ contains infinitely many surface subgroups $L$ of finite index whose
normaliser in the isometry group of the hyperbolic plane is precisely $G$. In particular, every compact Riemann
surface of genus at least $2$ has, for every group of its automorphisms, a finite unbranched regular cover whose
full automorphism group is precisely the lift of that group. Together with the solution of Fenchel's conjecture,
our result also shows that every cocompact NEC group is the normaliser of one of its surface subgroups, and that
every subgroup of finite index in an extended triangle group of hyperbolic type is the symmetry type of a finite
hypermap of that type; this recovers the hyperbolic case of a theorem of Jones on chiral covers of orientably regular hypermaps.
We formulate the method in a general setting and apply it also to regular covers of finite graphs,
giving a variant of an earlier result of the author and Spiga, and to the categories of all maps, all hypermaps and all
dessins d'enfants.

\medskip
\noindent
\emph{Keywords:} NEC group, Fuchsian group, normaliser, symmetry type, Riemann surface, regular covering,
hypermap, dessin d'enfant, graph covering, group acting on a tree.

\smallskip
{\sloppy\noindent
\emph{2020 Mathematics Subject Classification:} Primary 20H10, 30F10; Secondary 05C10, 05C25, 14H57, 20B25,
20E08, 20P05, 57M10.\par}
\end{abstract}

\section{Introduction and statements}
\label{sec:intro}

Constructing objects with prescribed symmetry is a classical problem in mathematics. 
Usually one aims at as much symmetry as possible, and constructions and classifications of
highly symmetrical objects appear on a regular basis in the literature. 
More intriguing, however, are objects whose symmetry is prescribed exactly, so that some symmetries are required and all others forbidden. 
Chiral polyhedra and maps, which admit every rotation but no reflection, are perhaps the most familiar examples.

The symmetry of an object is usually measured by its automorphism group, and the question of which groups
arise as automorphism groups of objects in a given category has been much studied. Every finite group (and in
some cases every countable group) has been shown to arise in a wide variety of
categories, such as graphs~\cite{Frucht,Sabidussi60} (and even classes as restricted as nut
graphs~\cite{BasicFowler}), distributive lattices~\cite{Birkhoff46}, Riemann
surfaces~\cite{Greenberg60} and compact Riemann surfaces~\cite[Thm.~6$'$]{Greenberg74} (see
also~\cite{JonesShort}; for a recent use of the latter result in the construction of minimal surfaces with
prescribed symmetries, see~\cite{Forstneric}), compact hyperbolic manifolds of any given
dimension~\cite{BelolipetskyLubotzky}, and abstract polytopes~\cite{SchulteWilliams,Doignon}, to name a few;
see~\cite{JonesRealisation} for a detailed account. In all of these results, however, the given group
is realised only up to isomorphism of abstract groups, with little or no control over the way it acts, and hence
over properties such as chirality.

If one wishes to retain this information, a natural device is available whenever the objects of a category
share a common universal object $\cU$. One lifts $\Aut(X)$ to the group of those automorphisms of $\cU$ that
project to automorphisms of $X$, and calls this lift, a subgroup of $\Aut(\cU)$, the \emph{symmetry type} of $X$.
(This notion should not be confused with the symmetry type of a Riemann surface in the sense of~\cite{BCGG01},
which concerns its anticonformal involutions.)
Typically, many properties of the action of $\Aut(X)$ on $X$
can be recovered from the symmetry type. For maps and hypermaps of a
given type, whose universal object is a tessellation preserved by an extended triangle group $\Gamma$, the
object is regular if and only if its symmetry type is $\Gamma$, and chiral if and only if it is $\Gamma^{+}$; for a compact Riemann
surface $X$ the symmetry type determines the quotient orbifold $X/\Aut(X)$, and in particular whether $X$ admits
anticonformal automorphisms. In this setup, the natural question to ask is the following.

\begin{question}
\label{q:general}
Given a category $\cC$ with a universal object as above,
 which subgroups of $\Aut(\cU)$ arise as symmetry types of the objects of $\cC$,
 or of a given subcategory of $\cC$?
\end{question}
Rather than set out the general framework at this point, we turn at once to the category of Riemann surfaces covered by
the hyperbolic plane, and to its subcategory of compact
surfaces of genus at least $2$, and return to the general framework in Section~\ref{sec:framework}.
 \medskip

Throughout the paper, let $\HH^2$ denote the hyperbolic plane, let $\Isom(\HH^2)\cong \PGL_2(\RR)$ be its
isometry group (including orientation-reversing isometries), and let $\Isom^+(\HH^2)\cong \PSL_2(\RR)$
be the index-two subgroup consisting of orientation-preserving isometries. An
\emph{NEC group} is a discrete subgroup $\Lambda$ of $\Isom(\HH^2)$ yielding a compact 
quotient space $\HH^2/\Lambda$, and a \emph{Fuchsian group} is an NEC group contained in $\Isom^+(\HH^2)$.
Cocompactness is thus built into our definition, this being the only case we consider; note that in the
literature NEC and Fuchsian groups are often not required to be cocompact. For emphasis, we nevertheless say
\emph{cocompact} in the main statements. 
For an NEC group $\Lambda$ we write
$\Lambda^{+}=\Lambda\cap\Isom^{+}(\HH^2)$.

As is well known, NEC and Fuchsian groups are closely related to the theory of compact Riemann surfaces. Namely, if $K$ is a
Fuchsian group without torsion, then the quotient space $\HH^2/K$ is an orientable closed surface of genus $\ge 2$,
which can be naturally endowed with a complex structure, turning $\HH^2/K$ into a compact Riemann surface.

Conversely, by  the celebrated Uniformisation Theorem,
every compact Riemann surface $X$ of genus at least $2$ is isomorphic to the quotient $\HH^2/K$ for some
torsion-free Fuchsian group $K\le \Isom^+(\HH^2)$, unique up to conjugation in $\Isom^+(\HH^2)$,
called the {\em uniformisation group} of $X$. Under the identification of $X$ with $\HH^2/K$, 
the  {\em automorphism group} $\Aut^{+}(X)$ of all conformal (biholomorphic) automorphisms of $X$, 
and the \emph{extended automorphism group} $\Aut^{\pm}(X)$, consisting of all conformal and anticonformal automorphisms,
satisfy
\[
\Aut^{\pm}(X) \> = \> \N_{\Isom(\HH^2)}(K)/K\qquad \text{and} \qquad \Aut^{+}(X)\> = \> \N_{\Isom^{+}(\HH^2)}(K)/K.
\]
In the terminology introduced above, the symmetry type of $X$ is thus the normaliser of $K$ in
$\Isom(\HH^2)$, which is always an NEC group (see Fact~\ref{fact:discreteN}).
Question~\ref{q:general} therefore takes the following concrete form, which, somewhat surprisingly, seems
not to have been stated explicitly in the literature.

\begin{question}
\label{q:main}
Is every NEC group the normaliser in $\Isom(\HH^2)$ of one of its torsion-free Fuchsian subgroups, or equivalently, does
every NEC group $G\le \Isom(\HH^2)$ project to the full automorphism group $\Aut^{\pm}(X)$
of some compact Riemann surface $X$ with uniformisation group $K\trianglelefteq G$?
\end{question}

The main purpose of this paper is to provide an affirmative answer to this question. In fact, we prove a slightly stronger
statement:

\begin{theorem}\label{thm:main}
Let $G$ be a cocompact NEC group and let $K\le G$ be a torsion-free subgroup of finite index. 
Then $K^{+}$ contains a finite-index subgroup $L$ such that
\[
\N_{\Isom(\HH^2)}(L)\;=\;G ,
\]
where $\N_{\Isom(\HH^2)}(L)$ denotes the normaliser of $L$ in $\Isom(\HH^2)$.
\end{theorem}

The hypothesis that $G$ contain a torsion-free subgroup of finite index is no restriction: by the solution
of Fenchel's conjecture~\cite{BN51,Fox52} every Fuchsian group contains such a subgroup, and the same
follows for an arbitrary NEC group $G$ upon applying this to $G^{+}$ (see for instance~\cite[Theorem~3.1]{FenchelNEC}). Applying Theorem~\ref{thm:main} to such a $K$ yields the following corollary, which
 resolves Question~\ref{q:main}.

\begin{corollary}
\label{thm:mainR}
For every cocompact NEC group $G$ there exists a torsion-free Fuchsian group $K\le G$
such that $G=\N_{\Isom(\HH^2)}(K)$ and, consequently, such that
the extended automorphism group $\Aut^{\pm}(X)$ of the compact Riemann surface $X=\HH^2/K$
equals $G/K$.
\end{corollary}

Theorem~\ref{thm:main} can also be paraphrased in the language
of (unbranched) regular covering projections of Riemann surfaces. Suppose that
$X$ is a compact Riemann surface of genus at least $2$ admitting a group of automorphisms $H \le\Aut^{\pm}(X)$.
We may assume that $X=\HH^2/K$, where $K$ is the uniformisation group, and so
$H = \Gamma/K$ for some NEC group $\Gamma \le \N_{\Isom(\HH^2)}(K)$. By Theorem~\ref{thm:main},
there exists a finite-index subgroup $L\le K$ such that $\N_{\Isom(\HH^2)}(L) = \Gamma$, and then
the automorphism group $\Aut^{\pm}(\tX)$ of the Riemann surface $\tX = \HH^2/L$
equals $\Gamma/L$. Moreover, the natural projection $\wp\colon\tX\to X$, mapping
the orbit $Lx$ to the orbit $Kx$, is a finite regular (unbranched)
covering projection of Riemann surfaces with deck group $K/L$, and $\Aut^{\pm}(\tX) = \Gamma/L$ is
precisely the lift of $H=\Gamma/K \cong (\Gamma/L) / (K/L)$ along $\wp$. This yields the following.

\begin{corollary}
\label{cor:surface}
Let $X$ be a compact  Riemann surface of genus at least $2$,
 and let $H\le\Aut^{\pm}(X)$ be an arbitrary group of automorphisms of $X$. Then $X$
admits a finite regular unbranched covering $\wp\colon\tX \to X$ such that $H$ lifts along $\wp$ and
$\Aut^{\pm}(\tilde X)$ is precisely the lift of $H$.
In particular, if $H\le\Aut^{+}(X)$, then $\tilde X$ admits no anticonformal
automorphism, so that $\Aut^{\pm}(\tilde X)=\Aut^{+}(\tilde X)$.
\end{corollary}

Let us now turn to Question~\ref{q:general} in the context of other categories, beginning with the category of maps and
hypermaps, which are closely related to Riemann surfaces. Recall that a \emph{map} is a cellular
embedding of a connected graph into a closed surface, orientable or non-orientable, and that \emph{hypermaps}
generalise maps by allowing an edge to be incident with more than two vertices (there are several ways of
formalising this concept; see, for example, the classical works~\cite{Cori75,Walsh75}, and~\cite{JonesSingerman78},
the survey~\cite{Siran13} or the monograph~\cite{JonesWolfart} for further background). A finite map on a closed
orientable surface endows it with a natural structure of a Riemann surface, in which the orientation-preserving
automorphisms of the map act as conformal automorphisms~\cite{JonesSingerman78}, and the same holds for
hypermaps~\cite{JonesSingerman96} (on a non-orientable surface one obtains a Klein surface in the same way). In this
sense, finite hypermaps on an orientable surface, once an orientation has been chosen, are essentially the
\emph{dessins d'enfants} of Grothendieck~\cite{Grothendieck}, the uniform ones corresponding to dessins of a
prescribed type (see~\cite{JonesSingerman96,JonesWolfart}). More precisely, and without going into details, a
uniform hypermap $\cH$ of {\em hyperbolic type} $(k,\ell,m)$ (that is, such that
$\frac{1}{k}+\frac{1}{\ell}+\frac{1}{m} < 1$) may be viewed as a tessellation of the compact Riemann or Klein
surface $\HH^2/K$, where $K$ is a torsion-free NEC group, by $2k$-gons, $2\ell$-gons and $2m$-gons, one of each
type meeting at every vertex of the tessellation. The automorphism group $\Aut(\cH)$ then consists of all
isometries of the surface $\HH^2/K$ preserving the tessellation and each of its three types of faces, and is
isomorphic to $\N_{\Dx}(K)/K$, where $\Dx:=\Dx(k,\ell,m)$ is the extended triangle group of the tessellation, that
is, the group of all isometries of $\HH^2$ preserving the tessellation together with each of its three types of
faces (see Section~\ref{ssec:NEC}). Since $K$ is an NEC group, it has finite index in $\Dx$, and the hypermap $\cH$
is finite; moreover, it is the torsion-freeness of $K$ that makes $\cH$ \emph{uniform}, in the sense that all
hypervertices, all hyperedges and all hyperfaces have valencies $k$, $\ell$ and $m$, respectively. If $\bar K\le K$ is a further subgroup of
finite index, then the quotient projection $\HH^2/\bar K\to\HH^2/K$ maps the one tessellation onto the other, and
is called a \emph{covering projection of hypermaps}; it is \emph{regular} when $\bar K\trianglelefteq K$, in which
case the deck group of the covering is $K/\bar K$. Translated into the language of hypermaps,
Theorem~\ref{thm:main} thus has the following consequence (see also Section~\ref{sec:permcat}, where hypermaps
reappear as an instance of the {\em permutational categories} as introduced by Jones~\cite{JonesCombCat}).

\begin{corollary}
\label{cor:hypermap}
Let $(k,\ell,m)$ be a hyperbolic triple, 
let $\cH$ be a finite uniform hypermap of type $(k,\ell,m)$, 
and let $H\le \Aut(\cH)$. Then there exists a finite uniform hypermap $\tilde{\cH}$ of the same type,
and a regular covering projection $\wp \colon \tilde{\cH} \to \cH$ such that $H$ lifts along $\wp$ and
$\Aut(\tilde{\cH})$ is the lift of $H$ along $\wp$.
\end{corollary}

Indeed, let $\cH=\HH^2/K$ with $K\le\Dx$ torsion-free of finite index, and let $\Gamma\le\Dx$ be the preimage of $H$,
so that $K\trianglelefteq\Gamma$ and $\Gamma/K=H$. Since $\Gamma$ has finite index in $\Dx$, it is an NEC group, and
Theorem~\ref{thm:main} yields a finite-index subgroup $L\le K^{+}$ with $\N_{\Isom(\HH^2)}(L)=\Gamma$. Hence
$\N_{\Dx}(L)=\Dx\cap\N_{\Isom(\HH^2)}(L)=\Gamma$, and the hypermap $\tilde{\cH}=\HH^2/L$ has the required properties.
Note that $\tilde{\cH}$ is orientable, even when $\cH$ is not.

Let us mention that, applied to an orientably regular hypermap $\cH$ (that is, one with
$K\trianglelefteq\Dx^{+}$, where $\Dx^{+}=\Delta(k,\ell,m)$ denotes the subgroup of orientation-preserving
elements of $\Dx$) and to the group $H$ of all its
orientation-preserving automorphisms (so that $H$ contains every rotation of $\cH$ but no reflection),
Corollary~\ref{cor:hypermap} shows that $\cH$ is covered by a \emph{chiral} hypermap of the same type, one
admitting no orientation-reversing automorphism at all. We thus recover the hyperbolic case of a theorem of
Jones~\cite{JonesChiral}, whose restriction
to maps of hyperbolic type was also proved by Reade and \v{S}ir\'{a}\v{n}~\cite{ReadeSiran}. Jones's theorem
generalises a conjecture of Singerman on the existence of chiral maps of every non-spherical type, which was
proved for hyperbolic types by
Conder, Huc\'{i}kov\'{a}, Nedela and \v{S}ir\'{a}\v{n}~\cite{CHNS}, and by Reade~\cite{Reade} with
alternating automorphism groups.
\medskip

\begin{remark}
\label{rem:nonhyperbolic}
The assumption in Corollary~\ref{cor:surface} that the genus of $X$ be at least $2$ cannot be omitted. The
Riemann sphere is simply connected, so its only connected unbranched covering is the identity, and the
conclusion of Corollary~\ref{cor:surface} fails for every proper subgroup $H$ of $\Aut^{\pm}(X)$. If
$X$ has genus $1$, then $X$ is a complex torus, and every connected unbranched covering $\tX\to X$ with $\tX$ compact is again a
complex torus, so that $\Aut^{\pm}(\tX)$ contains all translations of $\tX$ and is
infinite, whereas the lift of a finite group along a finite covering is finite; hence the conclusion fails for
every finite $H$. 

Similarly, the hyperbolicity assumption in Corollary~\ref{cor:hypermap} cannot be omitted. In the spherical
case $\frac1k+\frac1\ell+\frac1m>1$, consider the universal tessellation of the sphere. Since the sphere is
simply connected, this hypermap has no non-trivial unbranched coverings, and so the conclusion of
Corollary~\ref{cor:hypermap} fails for every proper subgroup $H$ of its automorphism group. In the Euclidean case $\frac1k+\frac1\ell+\frac1m=1$, the group
$\Dx(k,\ell,m)$ has a translation subgroup $T\cong\ZZ^2$ of finite index, which normalises each of its
sublattices. Hence, for a hypermap $\cH$ given by a proper sublattice $K$ of $T$ and for the trivial group
$H\le\Aut(\cH)$, no covering has the property required by Corollary~\ref{cor:hypermap}.
\end{remark}

\begin{remark}
\label{rem:abundance}
The proof of Theorem~\ref{thm:main} in Section~\ref{sec:proof} shows a little more. Namely, $L$ can be chosen
to be normal in $G$ and contained in a subgroup $K_0\le K$ with $K_0\trianglelefteq G$ such that
$K_0/L$ is a minimal normal subgroup of $G/L$ isomorphic to $(\Alt_n)^t$, where $t = [G:K_0]$ (see
Lemma~\ref{lem:main}). Moreover, such an $L$ exists
for every sufficiently large $n$. In particular, there are infinitely many subgroups $L$ satisfying the conclusion of
Theorem~\ref{thm:main}.
\end{remark}

\begin{remark}
The subgroup $L$ in Theorem~\ref{thm:main} is contained in the
orientation-preserving part $\Isom^{+}(\HH^2)$, so that $\HH^2/L$ is an \emph{orientable}
compact surface. When $K$ is normal in $G$ and not contained in $\Isom^{+}(\HH^2)$, it is an
interesting question whether one can instead always find such an $L$ that is
\emph{not} contained in $\Isom^{+}(\HH^2)$, yielding a non-orientable quotient
$\HH^2/L$. We note that in this variant the corresponding Fenchel-type statement
has not yet been established, but significant progress has been made in~\cite{FenchelNEC}.
\end{remark}

Let us briefly describe the idea of the proof of Theorem~\ref{thm:main}. After replacing $K$ by a suitable
subgroup, we may assume that $K$ is a surface group normal in $G$. Let $\Gamma:=\N_{\Isom(\HH^2)}(K)$. The key
observation (Lemma~\ref{lem:main}) is that, if $M$ is a normal subgroup of $K$ such that $K/M$ is a non-abelian
simple group and $\N_\Gamma(M)=K$, then the core $L$ of $M$ in $G$ satisfies $\N_\Gamma(L)=G$. Subgroups $M$ with
$K/M\cong\Alt_n$ and $\N_\Gamma(M)=K$ are found by comparing the number of all normal subgroups of $K$ with
quotient $\Alt_n$ with the number of those that are normalised by a larger subgroup of $\Gamma$ (Theorem~\ref{thm:master}), using the enumeration of homomorphisms from Fuchsian groups to symmetric and
alternating groups due to Liebeck and Shalev~\cite{LS04}. Finally, Siegel's lower bound on the area of hyperbolic
orbifolds bounds the index of $K$ in $\N_{\Isom(\HH^2)}(L)$, which, together with Lemma~\ref{lem:unique}, allows
us to replace $\Gamma$ by the whole of $\Isom(\HH^2)$ (see Section~\ref{ssec:proof}).

The method of proof of Theorem~\ref{thm:main} applies in other settings as well. Our main further application
concerns finite graphs, whose universal covers are trees. In Section~\ref{sec:graphs}, we prove the following
(see Theorem~\ref{thm:graphs} for a slightly more precise statement).

\begin{theorem}
\label{thm:graphsintro}
Let $Y$ be a finite connected graph of minimum valency at least $2$ which is not a cycle, and let
$H\le\Aut(Y)$. Then, for every sufficiently large integer $n$, the graph $Y$ has a finite connected regular cover
$\tY$ with deck group isomorphic to $(\Alt_n)^{|H|}$ such that $H$ is the largest subgroup of $\Aut(Y)$ that lifts
to $\tY$. If, in addition, the orders of the vertex-stabilisers in the automorphism groups of all finite connected
regular covers of $Y$ along which $H$ lifts are bounded, then $\tY$ can be chosen so that, moreover, $\Aut(\tY)$
is precisely the lift of $H$.
\end{theorem}

Theorem~\ref{thm:graphsintro} is essentially a variant of results of the author and
Spiga~\cite{PotocnikSpiga}. The difference is that the deck groups constructed there are $p$-groups, whereas here
the deck group is a direct product of non-abelian simple groups. Also, the techniques used in~\cite{PotocnikSpiga} and here are
different: the proofs in~\cite{PotocnikSpiga} rely on a module-theoretic argument going back to Bryant and
Kov\'acs~\cite{BryantKovacs}, whereas here we count homomorphisms to alternating groups. We do not know whether the boundedness
assumption in the second part of Theorem~\ref{thm:graphsintro} can be omitted (in the setting
of~\cite{PotocnikSpiga}, this was conjectured in~\cite[Conj.~11]{PotocnikSpiga}).

Combined with Bass--Serre theory, the first part of Theorem~\ref{thm:graphsintro} yields the following
result on virtually free groups, which is proved in Section~\ref{sec:permcat}.

\begin{theorem}
\label{thm:vfreeintro}
Let $A$ be a finitely generated virtually free group which is not virtually cyclic and has no non-trivial
finite normal subgroup, let $G$ be a subgroup of finite index in $A$, and let $K\le G$ be a torsion-free
subgroup of finite index. Then $K$ contains a subgroup $L$ of finite index such that $\N_A(L)=G$.
\end{theorem}

The hypotheses of Theorem~\ref{thm:vfreeintro} are satisfied, for example, by every free group of finite rank
at least $2$ and by every free product of two non-trivial finite groups other than $C_2*C_2$. In particular,
every subgroup of finite index in such a group $A$ is the normaliser in $A$ of a torsion-free subgroup of
finite index. Applied to the parent groups of the categories of all maps, of all hypermaps and of all dessins
d'enfants, Theorem~\ref{thm:vfreeintro} shows that in each of these categories every subgroup of finite index in
the parent group is the symmetry type of a finite object (see Corollary~\ref{cor:allhypermaps}). For maps,
this was recently proved by Lekše~\cite{Lekse}, using the results of~\cite{PotocnikSpiga}; see
Section~\ref{sec:permcat} for further comments.
\smallskip

Section~\ref{sec:prelim} contains the background material, both on NEC groups and on the general
group-theoretic facts, needed in the proof of Theorem~\ref{thm:main}, which is then carried out in Section~\ref{sec:proof}.
In Section~\ref{sec:framework}, we extract from this proof a general framework, which we then apply to graphs in
Section~\ref{sec:graphs}, and to permutational categories, including the categories of all maps and of all
hypermaps, in Section~\ref{sec:permcat}.

\subsection{On the creation of this paper and the use of AI}
\label{ssec:AI}

This paper is the result of work that spans two different eras of mathematical research, the pre-AI era and the
AI era (or, in the words of Terence Tao~\cite{TaoNumberphile}, the romantic era and the industrial era of
mathematics).
The author started wondering about the possibility of proving Theorem~\ref{thm:main}, and in particular its
consequence for hypermaps, back in 2024, when the AI tools available to him were not yet strong enough to
contribute much beyond a thorough literature search. He began serious work on the problem at the end of 2025,
and a few months later felt that he had come close to a proof, using methods similar to those
of~\cite{PotocnikSpiga}. In June 2026, the author decided to consult ChatGPT on the final missing parts, at which
point the AI suggested using non-abelian simple groups in place of $p$-groups as the deck groups. From that point
onward, the work took a form reminiscent of a collaboration between two mathematicians, with AI playing an
increasingly substantial role in this collaboration. 
In this sense, the paper was begun in the way papers used to be written in the past, and
finished in the way they will probably be written in the future.

The AI tools used were Anthropic's Claude (models Opus~4.8, Opus~5.5 and Fable~5.0) and OpenAI's ChatGPT (model
Sol~5.6). Besides the contribution described above, they were used for literature search, for exploratory
discussion of the arguments, and for drafting and copy-editing parts of the exposition. All mathematical
statements and proofs in this paper were verified by the author, who takes full responsibility for their
correctness.

\section{Preliminaries}
\label{sec:prelim}

Throughout the paper, we will use the following standard notation. For a subgroup $H$ of $G$ and $g\in G$,
we let $\N_G(H)$ and $\C_G(H)$ denote the normaliser and the centraliser of $H$ in $G$, and we write
$H^g = g^{-1}Hg$ for the conjugate of $H$ by $g$. Further, we let $\Core_G(H) = \bigcap_{x\in G}{H^x}$ denote the core of $H$ in $G$.
For groups $H$ and $X$, the sets of all homomorphisms and of all epimorphisms from $H$ to $X$ will be denoted by $\Hom(H,X)$ and $\Epi(H,X)$, respectively.
The set of irreducible complex characters of $X$ will be denoted by $\Irr(X)$.
The symmetric and the alternating group of degree $n$ will be denoted by $\Sym_n$ and $\Alt_n$, respectively, and
the symmetric group on a set $X$ by $\Sym(X)$.
An orientable closed surface of genus $\tg$ will be denoted by $\Sigma_\tg$, and the non-orientable closed surface of non-orientable genus $\tg$
by $N_\tg$. The fundamental group of a topological space ${\mathcal S}$ will be denoted by $\pi_1({\mathcal S})$.

In this paper, we will often use the notation $o(1)$ to denote a quantity tending to $0$ as the parameter named $n$ tends to infinity,
with all other parameters involved fixed. Also, we will write $f(n) \sim g(n)$ whenever $f(n) = g(n)(1+o(1))$, which is clearly equivalent to $\lim_{n\to \infty}f(n)/g(n)=1$
provided that $g(n) \not = 0$.

 \subsection{On Fuchsian and NEC groups}
 \label{ssec:NEC}

Here we collect some standard facts about NEC groups, which we shall refer to in the proofs.
For further reading,
we refer the reader to one of the standard papers or textbooks; see for example
\cite{BCGG01,BEGG,Singerman74}.
Recall that an NEC group is a discrete cocompact subgroup of $\Isom(\HH^2)$ and an NEC group is Fuchsian when it is
contained in $\Isom^+(\HH^2)$. In particular, every NEC group $\Gamma$ contains a Fuchsian group $\Gamma^+ = \Gamma \cap \Isom^+(\HH^2)$
as a subgroup of index at most $2$.
\medskip

For a triple $(k,\ell,m)$ of integers greater than or equal to $2$, the groups 
\begin{eqnarray*}
\Dx(k,\ell,m) & = & \bigl\langle a,b,c \;\bigm|\; a^2,\;b^2,\;c^2,\;(ab)^k,\;(ac)^\ell,\;(bc)^m \bigr\rangle,\\
\Delta(k,\ell,m) & = & \bigl\langle ba,ac,cb\bigr\rangle\; \cong\; \bigl\langle R,S,T \;\bigm|\;
R^k,\;S^\ell,\;T^m,\;RST \bigr\rangle,
\end{eqnarray*}
are called {\em the extended triangle group} and the {\em ordinary triangle group}. 
If $\tfrac1k+\tfrac1\ell+\tfrac1m<1$, then $\Dx(k,\ell,m)$ is an NEC group with $\Delta(k,\ell,m) = \Dx(k,\ell,m)^+$ being
its Fuchsian counterpart; we call the triple $(k,\ell,m)$ {\em hyperbolic} in this case.

To each NEC group $\Lambda$ one associates its \emph{signature}~\cite{Wilkie,Macbeath67}
\begin{equation}
\label{eqn:signature}
\sigma(\Lambda)=\bigl(\gamma;\pm;[m_1,\dots,m_r];
\{(n_{11},\dots,n_{1s_1}),\dots,(n_{b1},\dots,n_{bs_b})\}\bigr),
\end{equation}
which determines the topological type of the quotient orbifold $\HH^2/\Lambda$ and the following finite
presentation of $\Lambda$.
The generators are
\bigskip

\begin{tabular}{lll}
$x_i$, & $\text{ for } i\in \{1,\ldots, r\}$,\> & $\text{ satisfying } \> x_i^{m_i}=1$; \\
$c_{jl}$, & $\text{ for } j\in \{1,\ldots, b\}\text{ and } l \in \{0,\ldots, s_j\}$,\> & $\text{ satisfying } \> c_{jl}^2=1$ \\
 & & $\text{ and } \> (c_{j,l-1}c_{jl})^{n_{jl}}=1 \text{ for } l\ge1$; \\
$e_j$, & $\text{ for } j\in \{1,\ldots, b\}$,\> & $\text{ satisfying } \>   c_{js_j}=e_j^{-1}c_{j0}e_j$; 
\end{tabular}%
\smallskip

\begin{tabular}{ll}
$\!\begin{cases}
a_k,b_k,  & \text{ for } k\in \{1,\ldots,\gamma\},  \text{ if the sign is } +; \\
d_k, & \text{ for } k\in \{1,\ldots,\gamma\},   \text{ if the sign is } -. \\
\end{cases}$ &
\end{tabular}
\bigskip

\noindent
subject to an additional \emph{long relation}
\[
x_1\cdots x_r\, e_1\cdots e_b\, [a_1,b_1]\cdots[a_\gamma,b_\gamma]=1
\>\>\text{(sign $+$)}\quad \text{ or } \quad
x_1\cdots x_r\, e_1\cdots e_b\, d_1^{2}\cdots d_\gamma^{2}=1
\>\>\text{(sign $-$)}.
\]

The surface underlying the quotient orbifold $\HH^2/\Lambda$ is then a closed surface of genus $\gamma$
 (orientable for the sign $+$ and non-orientable for the sign $-$) with $b$ discs removed.
When interpreted as elements of $\Isom(\HH^2)$, the generators $x_i$ correspond to  rotations in $\Isom^+(\HH^2)$,
the generators $e_j$ (and also $a_k,b_k$ when the sign is $+$) are orientation-preserving 
isometries,  the generators $c_{jl}$ correspond to reflections, and the generators $d_k$ (when the sign is $-$) are
glide reflections.
In particular, if $\Lambda$ is Fuchsian, the sign in the signature is $+$ and $b=0$. Conversely, every NEC group with such a signature is Fuchsian:
\[
\Lambda \text{ is Fuchsian } \quad \Longleftrightarrow \quad \sigma(\Lambda) = (\gamma;+;[m_1,\dots,m_r];\{\,\}). 
\]
In this case we also write $\sigma(\Lambda) =  (\gamma;m_1,\dots,m_r)$.

A Fuchsian group with $r=0$, and thus  with signature $(\gamma;+;[];\{\,\})$, is the fundamental group $\pi_1(\Sigma_\gamma)$ of 
the closed orientable surface $\Sigma_\gamma$. Such a Fuchsian group is torsion-free;  in fact,
$\Lambda$ is torsion-free and contained in $\Isom^+(\HH^2)$ if and only if $\Lambda\cong\pi_1(\Sigma_g)$ with $g\ge2$.
Similarly, an NEC group with signature $(\gamma;-;[];\{\,\})$ is the fundamental group $\pi_1(N_\gamma)$ of the non-orientable closed surface of genus $\gamma$.

\begin{fact}[{cf.\  \cite[Definition~1.1.5, Theorem~1.1.6]{BCGG01}}]
\label{fact:RH}
The \emph{measure}  of an NEC group $\Lambda$ with signature as in \eqref{eqn:signature} is defined by
\[
\mu(\Lambda)\;=\;\eta\gamma+b-2+\sum_{i=1}^r\Bigl(1-\frac1{m_i}\Bigr)
+\frac12\sum_{j=1}^{b}\sum_{l=1}^{s_j}\Bigl(1-\frac1{n_{jl}}\Bigr),
\qquad \eta=\begin{cases}2,&\text{sign }+,\\ 1,&\text{sign }-,\end{cases}
\]
so that $\HH^2/\Lambda$ has hyperbolic area $2\pi\mu(\Lambda)$; in particular $0<\mu(\Lambda)<\infty$ for
every NEC group $\Lambda$.
If ${\bar{\Lambda}}\le\Lambda$ are two NEC groups, then
\[
\mu({\bar{\Lambda}})\;=\;[\Lambda:{\bar{\Lambda}}]\cdot\mu(\Lambda);
\]
in particular, ${\bar{\Lambda}}$ has finite index in $\Lambda$. Also, 
if $\Lambda$ is an NEC group and ${\bar{\Lambda}}$ is a finite-index subgroup of $\Lambda$,
 then ${\bar{\Lambda}}$ is an  NEC group, and then the above formula for its measure applies.
\end{fact}

Given two groups $\Gamma \le \Lambda \le \Isom(\HH^2)$, with $\Gamma$ an NEC group and $\Lambda$ discrete, observe that
the surjection $\HH^2/\Gamma \to \HH^2/\Lambda$ defined by $\Gamma x \mapsto \Lambda x$ (for $x\in\HH^2$) is continuous,
implying that $\HH^2/\Lambda$ is compact, and therefore $\Lambda$ is  an NEC group.
This observation, together with \cite[Lemma~9.9]{MacbeathSingerman}, results in the following:

\begin{fact}
\label{fact:discreteN}
If $\Gamma$ is an NEC group, then
$\N_{\Isom(\HH^2)}(\Gamma)$ is discrete and the index of $\Gamma$ in $\N_{\Isom(\HH^2)}(\Gamma)$ is finite.
In particular, $\N_{\Isom(\HH^2)}(\Gamma)$ is an NEC group.
\end{fact}

The next fact is a well-known consequence of a classical theorem of Siegel; it provides a uniform bound on
the index of an NEC group in any of its NEC overgroups.

\begin{fact}[{cf.\ Siegel \cite{Siegel45}}]
\label{fact:Siegel}
Every NEC group $\Lambda$ satisfies $\mu(\Lambda)\ge\tfrac1{84}$. Consequently, if $K\le\Lambda$ are two NEC
groups, then
\[
[\Lambda:K]\;=\;\frac{\mu(K)}{\mu(\Lambda)}\;\le\;84\,\mu(K).
\]
\end{fact}

Counting homomorphisms between two groups is one of the main tools in our proof of Theorem~\ref{thm:main}.
We first state a couple of classical formulas determining the number of
homomorphisms from the fundamental group of a compact surface in terms
of the representation zeta function of a finite group $X$, defined by
\[
\zeta^X(s)=\sum_{\chi\in\Irr(X)}\chi(1)^{-s}.
\]

\begin{fact}[{Frobenius \cite{Frobenius}; Frobenius--Schur \cite{FS06}; see also \cite{Jones95,Klug,Mednykh}}]
\label{fact:frob}
Let $X$ be a finite group, let $\Sigma_g$ be an orientable closed surface of genus $g\ge 2$ and let
$N_\gamma$ be a non-orientable closed surface of genus $\gamma \ge 3$.
Then
\begin{eqnarray*}
\bigl|\Hom(\pi_1(\Sigma_g),X)\bigr|& = &|X|^{2g-1} \sum_{\chi\in\Irr(X)}\chi(1)^{2-2g}\;=\;|X|^{2g-1}\,\zeta^X(2g-2);\\
 \bigl|\Hom(\pi_1(N_\gamma),X)\bigr| & = &|X|^{\gamma-1} \sum_{\chi\in\Irr(X)}\varepsilon(\chi)^{\gamma}\,\chi(1)^{2-\gamma}\; \le \; |X|^{\gamma-1}\,\zeta^X(\gamma-2)
\end{eqnarray*}
where $\varepsilon(\chi)\in\{0,\pm1\}$ is the Frobenius--Schur indicator.
\end{fact}

Finally, we state three facts proved by Liebeck and Shalev in \cite{LS04} that determine the asymptotic  behaviour of
the number of homomorphisms from a fixed group $\Gamma$ to alternating and symmetric groups,
which will be crucially used in our proof of Theorem~\ref{thm:main}.
The first two concern Fuchsian groups, while the third will be used, among other things, to deal with the
fundamental groups of hyperbolic non-orientable closed surfaces (which are NEC groups, but not Fuchsian).

In the following two facts, quoted from \cite{LS04}, the term ``Fuchsian group'' is used in the wider sense,
not requiring cocompactness; the statements therefore apply in particular to the cocompact groups considered
here.

\begin{fact}[{\cite[Thm.~1.12(v)]{LS04}}]
\label{fact:EpiHom}
If $\Gamma$ is a Fuchsian group with genus $\tg \ge 3$, then
\[
 \frac{\bigl| \Epi(\Gamma,\Alt_n) \bigr|}{\bigl| \Hom(\Gamma,\Alt_n) \bigr|} \quad \longrightarrow 1 \quad \text{ as } n \to \infty.
\]
\end{fact}

\begin{fact}[{\cite[Thm.~1.2]{LS04}}]
\label{fact:LSFuchs}
If $\Gamma$ is a Fuchsian group, then
\[
\bigl|\Hom(\Gamma,\Sym_n)\bigr|\> =\> (n!)^{\mu(\Gamma)+1+o(1)}.
\]
\end{fact}
\medskip

\begin{fact}[{\cite[Thm.~1.1, Cor.~2.7]{LS04}}]
\label{fact:zeta}
For every fixed $s>0$,
\[
\zeta^{\Sym_n}(s)\longrightarrow 2
\qquad\text{and}\qquad
\zeta^{\Alt_n}(s)\longrightarrow 1
\qquad (n\to\infty).
\]
Consequently, if $X \in \{\Sym_n,\Alt_n\}$, then, using Fact~\ref{fact:frob}, we conclude that (here and
below we freely write $|X|=(n!)^{1+o(1)}$, the factor $2$ distinguishing $|\Alt_n|$ from $n!$ being absorbed
into the exponent $o(1)$)
\begin{eqnarray*}
\bigl|\Hom(\pi_1(\Sigma_g),X)\bigr| &= & (n!)^{2g-1+o(1)} \> = \> (n!)^{\mu(\pi_1(\Sigma_g))+1+o(1)};\\
\bigl|\Hom(\pi_1(N_\gamma),X)\bigr| & \le & (n!)^{\gamma-1+o(1)} \> = \> (n!)^{\mu(\pi_1(N_\gamma))+1+o(1)}.
\end{eqnarray*}
\end{fact}

\subsection{Auxiliary lemmas}

Let us first record four elementary lemmas on finite groups. The first describes the extensions of a
non-abelian simple group by a group of prime order and is an easy exercise in the theory of group extensions; the
second describes the normal subgroups of a direct product of non-abelian simple groups and is a well-known
fact which has appeared in several textbooks and papers (for example, in \cite[1.6.3(b)]{KS}); the third is a
folklore subdirect-product statement, for which we include a short proof; the fourth asserts that a subgroup
of small index in a finite group which is isomorphic to a direct power of a non-abelian simple group without proper subgroups of small index is unique and normal, and will be used in the final step of the proof of
Theorem~\ref{thm:main} to control normalisers in the full isometry group of $\HH^2$.

\begin{lemma}
\label{lem:extgen}
Let $S$ be a non-abelian finite simple group, let $p$ be a prime, and let $E$ be a finite group with a
normal subgroup $S_0\cong S$ such that $E/S_0\cong C_p$. Then either $E\cong S\times C_p$, or $E$ is
isomorphic to a subgroup of $\Aut(S)$ containing $\Inn(S)$ as a subgroup of index $p$. Moreover, $S_0$ is the
unique subgroup of $E$ isomorphic to $S$, and $|\Aut(E)|\ge|S|$. In particular, if $S\cong\Alt_n$ with
$n\ge7$, then either $E\cong\Alt_n\times C_p$, or $p=2$ and $E\cong\Sym_n$.
\end{lemma}

\begin{proof}
Let $C:=\C_E(S_0)$, a normal subgroup of $E$. Then $C\cap S_0=Z(S_0)=1$, and therefore $C$ embeds into
$E/S_0\cong C_p$, implying that $|C|\in\{1,p\}$. If $|C|=p$, then $CS_0=C\times S_0$ has order $p\,|S|=|E|$,
and so $E=C\times S_0\cong S\times C_p$. If $C=1$, then the action of $E$ on $S_0$ by conjugation embeds $E$
into $\Aut(S_0)$, with the image containing $\Inn(S_0)\cong S$ as a subgroup of index $p$. If, moreover,
$S\cong\Alt_n$ with $n\ge7$, then $\Aut(S)\cong\Sym_n$ and $[\Sym_n:\Alt_n]=2$, so that $p=2$ and $E\cong\Sym_n$.

For the uniqueness, let $T\le E$ with $T\cong S$. Then $T$ and $S_0$ are both perfect groups, implying that
$T=[T,T]\le[E,E]=E'$. If $E=C\times S_0$, then $E'=S_0$. Similarly, if $C=1$, then $E'\le\Inn(S_0)$, since
$E/\Inn(S_0)$ is abelian, while $\Inn(S_0)=[\Inn(S_0),\Inn(S_0)]\le E'$. After identifying $S_0$ with $\Inn(S_0)$,
we thus have $E'=S_0$. In both cases $T\le E'=S_0$, and since $|T|=|S_0|$, we see that $T=S_0$.

Finally, $|\Aut(E)|\ge|\Inn(E)|=|E/Z(E)|$. In the first case $Z(E)=C$ has order $p$, so that
$|E/Z(E)|=|S|$; in the second case $Z(E)\le\C_E(S_0)=1$, so that $|E/Z(E)|=|E|\ge|S|$.
\end{proof}

\begin{lemma}[{\cite[1.6.3(b)]{KS}}]
\label{fact:AA}
Let $T=T_1\times\dots\times T_t$ with each $T_i$ finite non-abelian simple. Then every normal subgroup of $T$
 equals $\prod_{i\in J}T_i$ for some $J\subseteq\{1,\dots,t\}$. In particular, $T$ has exactly $t$ maximal normal subgroups, namely the groups $H_i=\prod_{j\ne i}T_j$ for $i=1,\dots,t$.
\end{lemma}

\begin{lemma}
\label{fact:BB}
Let $S$ be a finite non-abelian simple group and let $M_1,\dots,M_t$ be pairwise
distinct normal subgroups of a group $K$ such that each quotient $K/M_i$ is
isomorphic to $S$. Then the natural homomorphism
\[
\alpha \colon K \to K/M_1 \times \dots \times K/M_t,\qquad g \mapsto (M_1g, \dots, M_tg),
\]
is surjective with kernel $L:=M_1\cap\dots\cap M_t$. In particular, the
homomorphism induced by $\alpha$,
\[
\bar{\alpha} \colon K/L\;\longrightarrow\;K/M_1\times\dots\times K/M_t,
\]
is an isomorphism.
\end{lemma}

\begin{proof}
Clearly, $\alpha$ is a homomorphism with kernel $L$. We prove that $\alpha$ is surjective by induction on $t$,
the case $t=1$ being trivial. Let $t\ge2$ and put $L':=M_1\cap\dots\cap M_{t-1}$. By induction, the map
$g\mapsto(M_1g,\dots,M_{t-1}g)$ induces an isomorphism from $K/L'$ onto $K/M_1\times\dots\times K/M_{t-1}\cong S^{t-1}$,
under which $M_i/L'$ corresponds to the subgroup $H_i$ of Lemma~\ref{fact:AA}, for $1\le i\le t-1$. Hence
$M_1/L',\dots,M_{t-1}/L'$ are all the maximal normal subgroups of $K/L'$.

Since $K/M_t$ is simple, the only normal subgroups of $K$ containing $M_t$ are $M_t$ and $K$. Suppose that
$L'M_t=M_t$, that is, $L'\le M_t$. Then $M_t/L'$ is a normal subgroup of $K/L'$ with simple quotient, and hence
a maximal normal subgroup of $K/L'$. By the previous paragraph, $M_t=M_i$ for some $i\le t-1$, contradicting the
assumption that the subgroups $M_i$ are pairwise distinct. Therefore $L'M_t=K$.

Now let $g_1,\dots,g_t\in K$. By induction, there is $h\in K$ with $M_ih=M_ig_i$ for $1\le i\le t-1$. As
$K=L'M_t$, we can write $h^{-1}g_t=am$ with $a\in L'$ and $m\in M_t$. Put $g:=ha$. Since $a\in M_i$ and $M_i$ is
normal in $K$, we have $M_ig=M_ih=M_ig_i$ for $1\le i\le t-1$, and $M_tg_t=M_tham=M_tha=M_tg$. Hence
$\alpha(g)=(M_1g_1,\dots,M_tg_t)$, and $\alpha$ is surjective. Consequently, $\bar{\alpha}$ is an isomorphism.
\end{proof}

For a group $S$, let $m(S)$ denote the smallest index of a proper subgroup of $S$.
If $S$ is simple, then $m(S)$ is also the smallest degree of a faithful permutation representation of $S$.

\begin{lemma}
\label{lem:unique}
Let $S$ be a non-abelian finite simple group, let $q$ and $t$ be positive integers with $m(S)>q$, let $E$ be a finite group, and let $A,B\le E$ be subgroups with
\[
A\cong B\cong S^{t},\qquad [E:A]\le q\qquad\text{and}\qquad [E:B]\le q .
\]
Then $A=B$, and $A\trianglelefteq E$.
\end{lemma}

\begin{proof}
We first show that every proper subgroup of $S^{t}$ has index at least $m(S)$. Suppose, on the contrary,
that $H<S^{t}$ is a proper subgroup with $k:=[S^{t}:H]<m(S)$, and consider the transitive action of $S^{t}$
on the coset space $S^{t}/H$ of size $k$ by left multiplication. Let $S_i$ be one of the $t$ direct factors
of $S^{t}$. The kernel of the action of $S_i$ is a normal subgroup of $S_i$, hence trivial or all of $S_i$.
Were it trivial, $S_i$ would act faithfully on a set of size $k$; some orbit would then have length greater
than $1$, and the stabiliser of a point in that orbit would be a proper subgroup of $S_i$ of index at most
$k<m(S)$, contrary to the definition of $m(S)$. Hence every $S_i$ acts trivially, so that the action of
$S^{t}$ on $S^{t}/H$ is trivial; being transitive, it forces $k=1$ and $H=S^{t}$, a contradiction.

Next, consider the action of $E$ on the coset space $E/A$ by left multiplication, which has size
$k:=[E:A]\le q<m(S)$, and let $S_i$ be one of the $t$ direct factors of $A$. If $S_i$ acted non-trivially on $E/A$,
then some orbit of $S_i$ would have length greater than $1$ and at most $k<m(S)$, and the stabiliser of a point
in that orbit would be a proper subgroup of $S_i$ of index less than $m(S)$, which is impossible. Hence every
$S_i$, and therefore $A$, acts trivially on $E/A$, so that $A$ is contained in the kernel $\Core_E(A)$ of this
action. As $\Core_E(A)\le A$, this gives $\Core_E(A)=A$; that is, $A\trianglelefteq E$. The same argument shows
$B\trianglelefteq E$.

Finally, put $D:=A\cap B$. Since the set $AB$ has $|A|\,|B|/|D|$ elements and is contained in $E$, we have
\[
[A:D]\;=\;\frac{|AB|}{|B|}\;\le\;[E:B]\;\le\;q\;<\;m(S).
\]
As $D$ is a subgroup of $A\cong S^t$, the first paragraph of the proof shows that $D=A$, that is, $A\le B$. The
two groups having the same order, we conclude that $A=B$.
\end{proof}

Following the notation of~\cite{MoserWyman}, for a prime $p$, let $A_{n,p}$ denote the number of elements
$t\in\Sym_n$ with $t^p=1$. 
We will need the following estimate for $A_{n,p}$
(more precise asymptotic formulae for $A_{n,p}$, based on the
identity $\sum_{n\ge0}A_{n,p}\,z^n/n!=\exp(z+z^p/p)$ due to Jacobsthal~\cite{Jacobsthal}, were obtained by Moser
and Wyman~\cite[\S3]{MoserWyman}, and for $p=2$ by Chowla, Herstein and Moore~\cite{CHM51}).

\begin{lemma}
\label{lem:elem}
Let $p$ be a prime. As $n\to\infty$, the following estimates hold:
\begin{enumerate}
\item[\emph{(i)}] $A_{n,p} \le (n!)^{1-\frac1p+o(1)}$;
\item[\emph{(ii)}] $\displaystyle\sum_{t\in \Sym_n,\ t^p=1}\bigl|\C_{\Sym_n}(t)\bigr|^{m} \le n\,(n!)^{m}=(n!)^{\,m+o(1)}$ for every integer $m\ge1$.
\end{enumerate}
\end{lemma}

\begin{proof}
Since $p$ is a prime, an element $t\in\Sym_n$ satisfies $t^p=1$ if and only if all of its cycles have length $1$ or $p$.
Recall that two elements of $\Sym_n$ are conjugate if and only if they have the same cycle type, and that an
element with $a$ fixed points and $k$ cycles of length $p$, where $a+pk=n$, has a centraliser of order $a!\,k!\,p^k$
\cite[Prop.~1.1.1]{Sagan}. Hence the elements $t$ with $t^p=1$ form $\lfloor n/p\rfloor+1\le n$ conjugacy classes
$\cC_k$, $k\in\{0,\dots,\lfloor n/p\rfloor\}$, where $\cC_k$ consists of the elements with $k$ cycles of length $p$ and
$a=n-pk$ fixed points, and
\[
|\cC_k|\;=\;\frac{n!}{a!\,k!\,p^k} .
\]

To prove (i), let $k\in\{0,\dots,\lfloor n/p\rfloor\}$ and $a=n-pk$. 
Note that $n!/a!\le n^{n-a} = n^{pk}$. Further, since $e^k=\sum_{j=0}^\infty k^j/j!$, we see that $e^k\ge k^k/k!$, and thus, $k!\ge(k/e)^k$.
Therefore,
\[
|\cC_k|\;=\;\frac{n!}{a!\,k!\,p^k}\;\le\;\frac{n^{pk}}{k!}\;\le\;\Bigl(\frac{e\,n^p}{k}\Bigr)^{k}
\]
for $k\ge1$, while $|\cC_0|=1$, the class $\cC_0$ consisting of the identity alone.
Since the function $x\mapsto(e\,n^p/x)^x$ is increasing on the interval $(0,n^p]$, 
we thus have
\[
|\cC_k|\;\le\;\Bigl(\frac{e\,n^p}{n/p}\Bigr)^{n/p}\;=\;(ep)^{n/p}\,n^{(1-\frac1p)n}
\]
for every $k$. Since $n!\ge(n/e)^n$, we have
$n^{(1-\frac1p)n}\le e^{n}(n!)^{1-\frac1p}$, and since $A_{n,p}$ is the sum of the at most $n$ numbers $|\cC_k|$,
we conclude that
\[
A_{n,p}\;\le\;n\,\bigl(e\,(ep)^{1/p}\bigr)^{n}\,(n!)^{1-\frac1p}\;=\;(n!)^{1-\frac1p+o(1)}.
\]

Let us now prove  (ii). For each $k$, fix an element $t_k\in\cC_k$, and recall that
$|\cC_k|=n!/|\C_{\Sym_n}(t_k)|$, and that $|\C_{\Sym_n}(t)|=|\C_{\Sym_n}(t_k)|$ for every $t\in\cC_k$. Summing over the at most $n$ classes $\cC_k$, we obtain
\[
\sum_{t\in\Sym_n,\ t^p=1}\bigl|\C_{\Sym_n}(t)\bigr|^{m}\;=\;\sum_{k}|\cC_k|\,\bigl|\C_{\Sym_n}(t_k)\bigr|^{m}
\;=\;n!\sum_{k}\bigl|\C_{\Sym_n}(t_k)\bigr|^{m-1}\;\le\;n\,(n!)^{m} = (n!)^{m+o(1)},
\]
where we used $|\C_{\Sym_n}(t_k)|\le n!$ and the fact that  $n=(n!)^{o(1)}$.
\end{proof}

Finally, let us state a standard epimorphism-counting lemma which will be used repeatedly in the proof of Theorem~\ref{thm:main}.
Even though the lemma is standard, we include a proof for the sake of completeness.

\begin{lemma}
\label{lem:Epi}
Let $G$ and $H$ be arbitrary groups with $H$ finite.
Then
\[
|\{N \trianglelefteq G : G/N \cong H\}| = \frac{|\Epi(G,H)|}{|\Aut(H)|}.
\]
\end{lemma}

\begin{proof}
Let $\cN:=\{N\trianglelefteq G:G/N\cong H\}$ and let $\Phi\colon\Epi(G,H)\to\cN$
send each epimorphism $f\colon G\to H$ to $\Ker(f)$. It suffices to show that
every fibre $\Phi^{-1}(N)$ has cardinality $|\Aut(H)|$.

Fix $N\in\cN$ and an epimorphism $\pi\colon G\to H$ with $\Ker(\pi)=N$. Then
$\pi\in\Phi^{-1}(N)$, and so is $\alpha\circ\pi$ for every $\alpha\in\Aut(H)$.
Conversely, let $f\in\Phi^{-1}(N)$. For each $x\in H$ choose $\bar x\in G$ with
$\pi(\bar x)=x$ and set $\alpha(x)=f(\bar x)$. Since $\Ker(\pi)=\Ker(f)$, this is
independent of the choice of $\bar x\in\pi^{-1}(x)$ and defines a homomorphism
$\alpha\colon H\to H$ with $\alpha\circ\pi=f$. As $f$ is surjective, so is $\alpha$, and a surjective
endomorphism of a finite group is an automorphism; hence $\alpha\in\Aut(H)$. Consequently $\Phi^{-1}(N)=\{\alpha\circ\pi:\alpha\in\Aut(H)\}$, and,
$\pi$ being surjective, these epimorphisms are pairwise distinct. Therefore
$|\Phi^{-1}(N)|=|\Aut(H)|$, as claimed.
\end{proof}

\section{The proof of Theorem~\ref{thm:main}}
\label{sec:proof}

This section is devoted to the proof of Theorem~\ref{thm:main}. The proof is
divided into four steps, with each step presented in its own subsection.

\subsection{Step 1: Additional restrictions on the group \texorpdfstring{$K$}{K}}
\label{sec:red}

The first step of the proof of Theorem~\ref{thm:main} is a reduction to the case where the following additional  hypothesis holds:  
\[
K\trianglelefteq G,\qquad K\le G^{+},\qquad
K\cong\pi_1(\Sigma_{\tg})\> \text{ with } \> 
\tg \ge 3. \tag*{$(\mathbf H)$}
\]

\begin{lemma}
\label{lem:red}
Theorem~\ref{thm:main} holds provided that it holds under the additional \HypH.
\end{lemma}

\begin{proof}
Assume that Theorem~\ref{thm:main} holds under \HypH, and
let $G$ and $K$ be as in the original hypothesis of Theorem~\ref{thm:main}.
Then $K^+$ is torsion-free of finite index in $G$, and therefore
 $K^+ \cong \pi_1(\Sigma_g)$ with $g\ge 2$ and $\mu(K^+) = 2g -2 \ge 2$.

Let $K^{\circ}$ be the core of $K^+$ in $G$.
Then $K^{\circ}$ is normal and of finite index in $G$, contained in $G^+$, and, as a subgroup of the torsion-free group $K^+$,
torsion-free itself.
By Fact~\ref{fact:RH},
$K^{\circ}\cong\pi_1(\Sigma_{\gc})$ with $\mu(K^{\circ})=[K^+:K^{\circ}]\,\mu(K^+)\ge 2$.

Further, let $\tilde K := [K^{\circ},K^{\circ}](K^{\circ})^{2}$ and observe that $K^{\circ}/\tilde K \cong \ZZ_2^{2\gc}$, implying that $\tilde K$ is a proper
finite-index characteristic subgroup of $K^{\circ}$, and thus normal in $G$. Moreover,
$\tilde K \cong \pi_1(\Sigma_{\tg})$ with $2 {\tg} - 2 = \mu(\tilde K) = [K^{\circ}:\tilde K] \mu(K^{\circ}) =2^{2\gc} \mu(K^{\circ}) \ge 16\cdot 2 = 32$,
where we used $\gc\ge 2$ and $\mu(K^{\circ})\ge 2$.
In particular, $\tg \ge 17$.

Hence $(G,\tilde K)$ satisfies \HypH\  as well as the original hypothesis of Theorem~\ref{thm:main} with
$\tilde K$ in the role of $K$. Since we are assuming that Theorem~\ref{thm:main} holds under \HypH, we can conclude
that there exists a finite-index subgroup $L\le\tilde K$ with $\N_{\Isom(\HH^2)}(L)=G$.
As $L\le\tilde K\le K^{\circ}\le K^+$ and $[K^+:L]<\infty$,
this $L$ is exactly the subgroup required by Theorem~\ref{thm:main} for
$(G,K)$.
\end{proof}

For the rest of the proof we shall assume that the groups $G,K$ satisfy not only the hypothesis of Theorem~\ref{thm:main}, but also \HypH.

\subsection{Step 2: Reduction to the existence of an appropriate subgroup \texorpdfstring{$M$}{M} of \texorpdfstring{$K$}{K}}

The following lemma is of interest on its own and reduces the proof of Theorem~\ref{thm:main} to a much simpler situation of
counting epimorphisms from surface groups to finite simple groups.

\begin{lemma}
\label{lem:main}
Let $\Gamma$ be a group and let $M\le K\le G\le\Gamma$ be a chain of subgroups of finite index in $\Gamma$ such that
\begin{enumerate}
\item[\emph{(i)}] $K\trianglelefteq \Gamma$;
\item[\emph{(ii)}] $\N_\Gamma(M)=K$;
\item[\emph{(iii)}] $K/M \cong S$ for some non-abelian simple group $S$.
\end{enumerate}
Let $L=\Core_G(M)=\bigcap_{g\in G}M^g$ be the core of $M$ in $G$. Then the following hold:
\begin{enumerate}
\item[\emph{(a)}]  $\N_\Gamma(L)=G$;
\item[\emph{(b)}]  $K/L$ is a minimal normal subgroup of $G/L$, and $K/L \cong S^t$ where $t=[G:K]$.
\end{enumerate}
\end{lemma}

\begin{proof}
Let $t$ be the index of $K$ in $G$ and let $g_1, \ldots, g_t$ be a complete set of representatives of the coset space $G/K$.
Since $K$ is normal in $G$, we see that each conjugate $M^g$, $g\in G$, is contained in $K$, and since $K$
 is the normaliser of $M$ in $\Gamma$ (and hence in $G$), we see that
\[
\Omega \> := \> \{ M^g : g \in G\}\> = \> \{M_1, M_2, \ldots, M_t\} \quad \text{where} \quad M_i = M^{g_i} \text { are pairwise distinct}.
\]
The core $L$ of $M$ in $G$ is therefore equal to the intersection
\[
 L = M_1 \cap M_2 \cap \ldots \cap M_t.
\]
Since $K/M_i \cong K/M \cong S$, Lemma~\ref{fact:BB} implies that
the natural homomorphism
\[
\bar{\alpha} \colon K/L\;\longrightarrow\;K/M_1\times\dots\times K/M_t 
\]
is an isomorphism, and thus $K/L \cong S^t$. Let us henceforth identify $K/L$ with its image $\bar{\alpha}(K/L)$.
Since $(K/L) / (M_i/L) \cong K/M_i \cong S$, the subgroups $M_i/L$ are
(pairwise distinct) maximal normal subgroups of $K/L$, and by Lemma~\ref{fact:AA}, each maximal normal subgroup
$N/L \trianglelefteq K/L$ is one of the $M_i/L$. We have thus shown that
\begin{equation}
\label{eqn:star}
\text{if } L\le N \trianglelefteq K \text{ and } K/N \cong S, \text{ then }
N = M^{g} \text{ for some } g\in G.
\end{equation}
Finally, suppose that $x\in \N_\Gamma(L)$. Since $K$ is normal in $\Gamma$ and $x$ normalises both $K$ and $L$,
we see that $L \trianglelefteq M^x \trianglelefteq K$ with $K/(M^x) \cong K/M \cong S$. By \eqref{eqn:star} it follows that $M^x = M^g$ for some $g\in G$.
But then $xg^{-1} \in \N_\Gamma(M) = K$, implying that $x\in G$. This shows that $\N_\Gamma(L) \le G$; and since $L=\Core_G(M)$
is normal in $G$, we have $G\le\N_\Gamma(L)$, whence $\N_\Gamma(L) = G$.

Finally, we record that $K/L$ is a \emph{minimal} normal subgroup of $G/L$, with $t = [G:K]$ simple direct
factors. Indeed, conjugation by $G$ permutes the set $\Omega = \{M_1,\dots,M_t\}$ transitively, since
$\Omega$ is a single $G$-orbit; under the isomorphism $\bar\alpha$ it therefore permutes the $t$ simple
direct factors of $K/L\cong S^t$ transitively. By Lemma~\ref{fact:AA} every normal subgroup of $S^t$ is a
product of a subset of these factors, so the only $G$-invariant ones are the trivial subgroup and the whole
of $K/L$; that is, $K/L$ is minimal normal in $G/L$.
\end{proof}

\subsection{Step 3: Existence of an appropriate subgroup \texorpdfstring{$M$}{M} of \texorpdfstring{$K$}{K}}
\label{sec:count}

The following theorem provides the subgroup $M$ required in Lemma~\ref{lem:main}. Its proof crucially uses
results of Liebeck and Shalev \cite{LS04} on the asymptotic enumeration of
homomorphisms from a fixed Fuchsian group to the alternating group $\Alt_n$ as $n\to \infty$.

\begin{theorem}
\label{thm:master}
Let $\Gamma$ be an NEC group, and let $K \trianglelefteq \Gamma$ be such that $[\Gamma:K] < \infty$, $K\le \Gamma^+$, and $K\cong \pi_1(\Sigma_\tg)$ with $\tg \ge 3$.
For a positive integer $n$, let
\[
\cK_n:=\{\,M\trianglelefteq K:\ K/M\cong\Alt_n\,\}.
\]
 Then $\cK_n \neq \emptyset$ for all sufficiently large $n$, and
\[
\frac{\bigl|\{M \in \cK_n :\N_\Gamma(M)=K\} \bigr|}{\bigl|\cK_n\bigr|} \> \longrightarrow \> 1\quad \text{ as } \> n\to\infty.
\]
In particular, for all sufficiently large $n$, there exists $M \in\cK_n$ with $\N_\Gamma(M)=K$.
\end{theorem}

\begin{proof}
Throughout the proof we tacitly assume that $n\ge 7$, so that
$\Alt_n$ is simple, $\Aut(\Alt_n)=\Sym_n$ and $\Aut(\Sym_n)=\Sym_n$; in particular
$|\Aut(\Alt_n)|=|\Aut(\Sym_n)|=n!$.
By Lemma~\ref{lem:Epi} applied to $K$ and $\Alt_n$, Fact~\ref{fact:EpiHom} applied to the Fuchsian group $K$, and then
Fact~\ref{fact:zeta}, we see that

\begin{equation}
\label{eqn:cKn}
|\cK_n| \> = \> \frac{ \bigl|\Epi(K,\Alt_n)\bigr|}{n!} \> \sim \> \frac{ \bigl|\Hom(K,\Alt_n)\bigr|}{n!} = \frac{ (n!)^{2\tg -1 + o(1)}}{n!} = (n!)^{2\tg -2 + o(1)}.
\end{equation}
Since $\tg\ge3$, the right-hand side tends to infinity; in particular $\cK_n\neq\emptyset$ for all
sufficiently large $n$, so the ratio in the statement is well defined.

Let us now find an asymptotic upper bound on the size of the set $\{M \in \cK_n :\N_\Gamma(M) \not =K\}$.
Let $\cP$ be the set of all groups $\Gq$ satisfying
\begin{equation}
\label{eq:Gammaq}
K< \Gq  \le \Gamma,\quad \text{ with } [\Gq:K]=p \text{ for some prime } p,
\end{equation}
and for $\Gq\in\cP$ write $\cK_n(\Gq) = \{\,N\in\cK_n:\ N\trianglelefteq\Gq\,\}$.
Note that $\cP$ is finite and independent of $M$, since it is in bijection with the set of subgroups
of prime order of the finite group $\Gamma/K$.
Take now $M\in \cK_n$ such that $\N_\Gamma(M) \not = K$. Since $K\trianglelefteq \N_\Gamma(M)$, we see that then $K< \N_\Gamma(M)$, and by taking
an intermediate group $\Gq$ with $K<\Gq\le  \N_\Gamma(M)$ and $[\Gq:K]$ a prime, we obtain a group $\Gq\in\cP$
with $M\trianglelefteq\Gq$; that is, $M\in\cK_n(\Gq)$. This shows that

\begin{equation}
\label{eqn:first}
 \bigl|\{M \in \cK_n :\N_\Gamma(M) \not = K\} \bigr| \> \>\le \>\> \sum_{\Gq \in \cP} \bigl| \cK_n(\Gq) \bigr|.
\end{equation}

We next prove that for each group $\Gq \in \cP$, the following holds:
\begin{equation}
\label{eqn:EpiEpi}
| \cK_n(\Gq)|
\;\le\;
\frac{\bigl(2p^{d(\Gq)}+1\bigr)\,\bigl|\Hom(\Gq,\Sym_n)\bigr|}{n!},
\end{equation}
where $p=[\Gq:K]$, and where $d(\Gq)$ denotes the number of elements in a fixed finite generating set of $\Gq$.
Indeed, take $M \in \cK_n(\Gq)$ and observe that
 $K/M\cong\Alt_n$, and $(\Gq/M)/(K/M)\cong\Gq/K\cong C_p$.
 By Lemma~\ref{lem:extgen}, $\Gq/M$ is isomorphic to $C_p\times\Alt_n$
or to $\Sym_n$. Moreover,  $|\Aut(C_p\times\Alt_n)|\ge|\Alt_n|=n!/2$ by
Lemma~\ref{lem:extgen}. Hence, by Lemma~\ref{lem:Epi},
\[
| \cK_n(\Gq)|\;\le\;\frac{\bigl|\Epi(\Gq,C_p\times\Alt_n)\bigr|}{|\Aut(C_p\times\Alt_n)|}
+\frac{\bigl|\Epi(\Gq,\Sym_n)\bigr|}{|\Aut(\Sym_n)|}
\;\le\;\frac{2\,\bigl|\Hom(\Gq,C_p\times\Alt_n)\bigr|+\bigl|\Hom(\Gq,\Sym_n)\bigr|}{n!} .
\]
Since, clearly,
\[
\bigl|\Hom(\Gq,C_p\times\Alt_n)\bigr|\;=\;\bigl|\Hom(\Gq,C_p)\bigr|\cdot\bigl|\Hom(\Gq,\Alt_n)\bigr|
\;\le\;\bigl|\Hom(\Gq,C_p)\bigr|\cdot\bigl|\Hom(\Gq,\Sym_n)\bigr| ,
\]
it follows that
\[
| \cK_n(\Gq)|\;\le\;
\frac{\bigl(2\,\bigl|\Hom(\Gq,C_p)\bigr| +1\bigr)\bigl|\Hom(\Gq,\Sym_n)\bigr|}{n!} .
\]
The inequality (\ref{eqn:EpiEpi}) now follows from the fact that every homomorphism from $\Gq$ to $C_p$ is determined by the images of $d(\Gq)$ generators.
\medskip

Let us now prove the following inequality:
\begin{equation}
\label{eqn:upper}
\bigl|\Hom(\Gq,\Alt_n)\bigr|\;\le\;\bigl|\Hom(\Gq,\Sym_n)\bigr|\;\le\;(n!)^{\,\mu(\Gq)+\frac32+o(1)} .
\end{equation}
The first inequality is immediate and was already used in the proof of the inequality (\ref{eqn:EpiEpi}).
It therefore suffices to prove the latter.

Set $\mu_\Lambda:=\mu(\Gq)$ and observe that by Fact~\ref{fact:RH},
\[
 \mu_\Lambda=\frac{\mu(K)}{p}=\frac{2\tg-2}{p}.
\] 
If $\Gq \le \Gamma^+$, that is, if $\Gq$ is Fuchsian, then the claim (in an even stronger form) follows from Fact~\ref{fact:LSFuchs}.
We may therefore restrict to the case where $\Gq \not \le \Gamma^+$.
Since then $K \le \Gq^+ < \Gq$, $[\Gq:\Gq^+] = 2$, and $[\Gq:K] = p$, a prime, we see that $p=2$
and $K=\Gq^+$. Recall that $K\cong\pi_1(\Sigma_{\tg})$, so that, by Section~\ref{ssec:NEC}, $\sigma(\Gq^+) =(\tg;+;[\ ];\{\,\})$.
In particular $\Gq^{+}$ is torsion-free, and this alone forces the signature of $\Gq$ to have no proper
periods and no non-empty period cycles: a proper period $m_i\ge2$ would provide an elliptic rotation of order
$m_i$, and a link $n_{jl}\ge2$ in a period cycle would provide the elliptic element $c_{j,l-1}c_{jl}$ of order
$n_{jl}$, both being non-trivial orientation-preserving elements of finite order, hence non-trivial torsion
elements of $\Gq^{+}$. Only empty period cycles can therefore remain, and so
\[
\sigma(\Gq) = (\gamma;\pm;[\ ];\{(\,)^b\})
\]
for some $b\ge0$ and $\gamma \ge 0$. By Section~\ref{ssec:NEC} the presentation
is, for sign $+$,
\[
\begin{aligned}
\Gq=\bigl\langle\,& e_1,\dots,e_b,\ c_1,\dots,c_b,\,
a_1,b_1,\dots,a_\gamma,b_\gamma \ \big|\\
& c_j^{2}=1,\quad e_j^{-1}c_je_j=c_j\quad (1\le j\le b),\\
& e_1\cdots e_b\,[a_1,b_1]\cdots[a_\gamma,b_\gamma]=1
\,\bigr\rangle,
\end{aligned}
\]
and for sign $-$ the same with $a_1,b_1,\dots,a_\gamma,b_\gamma$ replaced by
$d_1,\dots,d_\gamma$ and the long relation
$e_1\cdots e_b\,d_1^{2}\cdots d_\gamma^{2}=1$. In both cases
$\mu_\Lambda=\eta\gamma+b-2$, where $\eta=2$ (sign $+$) or $\eta=1$ (sign $-$).

If $b=0$, then $\Gq$ is a surface group, and since it is not Fuchsian by assumption, we see that $\Gq\cong\pi_1(N_\gamma)$.
Fact~\ref{fact:zeta} with
$\gamma-2=\mu_\Lambda\ge2$ gives
\[
|\Hom(\Gq,{\Sym_n})|\le (n!)^{\gamma-1+o(1)} = (n!)^{\mu_\Lambda+1+o(1)} .
\]

If $b\ge1$, we find an upper bound on the number of homomorphisms $\phi\in\Hom(\Gq,{\Sym_n})$ by 
counting the number of possible images of each of the generators of $\Gq$.
Write $t_j:=\phi(c_j)$ and $u_j:=\phi(e_j)$. Then
$t_j^{2}=1$ for all $j$, and $u_j\in\C_{\Sym_n}(t_j)$ for all $j$.
Since in the long relation $u_1\cdots u_b\,\phi(W)=1$,
where $W=[a_1,b_1]\cdots[a_\gamma,b_\gamma]$ (sign $+$) or
$W=d_1^{2}\cdots d_\gamma^{2}$ (sign $-$),  the element
$u_b$ occurs exactly once, it is determined by the remaining images,
\[
u_b=(u_1\cdots u_{b-1})^{-1}\,\phi(W)^{-1}.
\]
Thus a homomorphism $\phi\in\Hom(\Gq,{\Sym_n})$ is completely determined by the choice of
$b-1$ ordered pairs $(t_j,u_j) \in \Sym_n^2$, with $j\in \{1, \ldots, b-1\}$, satisfying $t_j^{2}=1$ and
$u_j\in\C_{\Sym_n}(t_j)$, giving $\sum_{t^2=1}|\C_{\Sym_n}(t)|$ choices per pair;
then by the choice of the remaining element $t_b$ with $t_b^2=1$, giving additional $A_{n,2}$ choices;
and finally by the images of the $\eta\gamma$ generators $a_k,b_k$ (or $d_k$), yielding at most $n!$ choices
each. Hence, by Lemma~\ref{lem:elem} (applied with $p=2$ and $m=1$),
\[
|\Hom(\Gq,{\Sym_n})|\;\le\;
\Bigl(\sum_{t^2=1}|\C_{\Sym_n}(t)|\Bigr)^{\!b-1}\cdot A_{n,2}\cdot (n!)^{\eta\gamma}
\;\le\;(n!)^{\,(b-1)+\frac12+\eta\gamma+o(1)}
\;=\;(n!)^{\,\mu_\Lambda+\frac32+o(1)} ,
\]
the exponent identity being
$(b-1)+\tfrac12+\eta\gamma=(\eta\gamma+b-2)+\tfrac32=\mu_\Lambda+\tfrac32$.
Note that the element $u_b$ produced by the long relation need not satisfy the surviving relation
$u_b\in\C_{\Sym_n}(t_b)$; disregarding that condition can only increase the number of tuples counted, which
is legitimate since an upper bound is sought.
In all cases $|\Hom(\Gq,\Sym_n)|\le(n!)^{\mu_\Lambda+\frac32+o(1)}$, 
and the inequality (\ref{eqn:upper}) is thus proved.
\medskip

Combining (\ref{eqn:upper}) with (\ref{eqn:EpiEpi}), and taking into account that $\mu_\Lambda = \mu(K)/p \le \mu(K)/2 \> = \> \tg -1$,
and that $2p^{d(\Gq)}+1$ does not depend on $n$, we see that
\begin{equation}
\label{eqn:cKnq}
| \cK_n(\Gq)| \> \le \> \frac{\bigl(2p^{d(\Gq)}+1\bigr) (n!)^{\,\mu_\Lambda+\frac32+o(1)}}{n!} \> = \> (n!)^{\,\mu_\Lambda+\frac12+o(1)} \> \le  \> (n!)^{\,\tg-\frac12+o(1)}.
\end{equation}

Since $\cP$ is in bijection with the set of subgroups of prime order of the finite group $\Gamma/K$, we have
$|\cP|\le[\Gamma:K]$; moreover $\cP$ is a fixed finite set, independent of $n$, so the finitely many $o(1)$
terms occurring in \eqref{eqn:cKnq} for the various $\Gq\in\cP$ may be replaced by their maximum. Together
with the inequality \eqref{eqn:first}, this yields
\begin{equation}
\label{eqn:stevec}
 \bigl|\{M \in \cK_n :\N_\Gamma(M) \not = K\} \bigr| \> \le \> \sum_{\Gq \in \cP} \bigl| \cK_n(\Gq) \bigr| \> \le \>
[\Gamma:K] \, (n!)^{\,\tg-\frac12+o(1)} \> = \>  (n!)^{\,\tg-\frac12+o(1)}.
\end{equation}

By combining estimate (\ref{eqn:cKn}) with (\ref{eqn:stevec}), we see that
\[
\frac{\bigl|\{M \in \cK_n :\N_\Gamma(M)\not =K\} \bigr|}{\bigl|\cK_n\bigr|} \> \le \>
\frac{ (n!)^{\,\tg-\frac12+o(1)}}{(n!)^{2\tg-2+o(1)}} \> = \>
(n!)^{\, \frac{3}{2}-\tg+o(1)},
\]
and since we are assuming that $\tg\ge 3$, this tends to $0$ as $n$ grows. This concludes the proof of Theorem~\ref{thm:master}.
\end{proof}

\subsection{Step 4: Wrapping it up}
\label{ssec:proof}

Let us finally wrap up the proof of Theorem~\ref{thm:main}.
Let $G$ and  $K$ be as in the statement of the theorem. By
Lemma~\ref{lem:red} we may assume that $(G,K)$ also satisfies \HypH, namely that
$K\trianglelefteq G$, $K\le G^{+}$, and
$K\cong\pi_1(\Sigma_{\tg})$ with $\tg\ge3$. Let $t:=[G:K]$ and let
\[
\Gamma\;:=\;\N_{\Isom(\HH^2)}(K).
\]
Since $K$ is an NEC group, Fact~\ref{fact:discreteN} shows that $\Gamma$ is an NEC group containing $K$ as a
normal subgroup of finite index; and since $K\trianglelefteq G$ by \HypH, we also have $G\le\Gamma$.
Also, let
\[
q\;:=\;\bigl\lceil 84\,\mu(K)\bigr\rceil ,
\]
so that, by Fact~\ref{fact:Siegel}, the index of $K$ in any NEC group containing $K$ is at most $q$. Note
that $q$ depends on $K$ alone.
We may now apply Theorem~\ref{thm:master} to the groups $K$ and $\Gamma$.
Choosing $n$ large enough that, in addition,
\[
n\;\ge\;7\qquad\text{and}\qquad n\;>\;q\,,
\]
we thus obtain a subgroup $M\trianglelefteq K$ with
\[
K/M\;\cong\;\Alt_n\qquad\text{and}\qquad \N_{\Gamma}(M)\;=\;K .
\]
Let
\[
L\;:=\;\Core_G(M).
\]
By Lemma~\ref{lem:main}, applied to the chain $M\le K\le G\le\Gamma$ of finite-index subgroups of $\Gamma$,
 we obtain:
\begin{equation}
\label{eqn:NGL}
\N_{\Gamma}(L)\;=\;G, \quad K/L\;\cong\;(\Alt_n)^{t}, \quad \text{and} \quad K/L \text{ is a minimal normal subgroup of } G/L.
\end{equation}

It remains to lift the equality $\N_{\Gamma}(L)=G$ of \eqref{eqn:NGL} from the normaliser in $\Gamma$ to
the normaliser in the whole of $\Isom(\HH^2)$. Let
\[
\Lambda\;:=\;\N_{\Isom(\HH^2)}(L),
\]
so that $\Lambda\cap\Gamma=\N_\Gamma(L)=G$ by \eqref{eqn:NGL}.
Since $L$, being a finite-index subgroup of the NEC group
$K$, is an NEC group, it follows that $\Lambda$ is an NEC group by Fact~\ref{fact:discreteN}.
 Since $L$, being the core of $M$ in $G$, is normal in $G$, and since $K\le G$, we see that
 $K\le\Lambda$.

Let us now show that $\Lambda\le\Gamma$.
To see this, let $x\in\Lambda$ be arbitrary, and note that $K^x\le\Lambda$, since $K\le\Lambda$ and
$x\in\Lambda$. Both $K$ and $K^x$ are NEC groups with $\mu(K^x)=\mu(K)$.
Hence, by Fact~\ref{fact:Siegel} and the definition of $q$,
\[
[\Lambda:K]\;\le\;q\qquad\text{and}\qquad [\Lambda:K^x]\;\le\;q .
\]
Since $L\trianglelefteq\Lambda$ and since
$[\Lambda:L]<\infty$ by Fact~\ref{fact:RH}, we may pass to the finite quotient
$E:=\Lambda/L$ and consider its subgroups
\[
A\;:=\;K/L\qquad\text{and}\qquad B\;:=\;K^x/L .
\]
By \eqref{eqn:NGL} we have $A\cong(\Alt_n)^t \cong B$.
Moreover $[E:A]=[\Lambda:K]\le q$ and $[E:B]=[\Lambda:K^x]\le q$.
A proper subgroup of index $k$ in $\Alt_n$ would embed $\Alt_n$ into $\Sym_k$, which is impossible for $k<n$ since
$|\Alt_n|=n!/2>k!$; as $\Alt_{n-1}$ has index $n$, this shows that $m(\Alt_n)=n$, whence $m(\Alt_n)>q$ by
the choice of $n$.
We can now apply Lemma~\ref{lem:unique} to conclude that $A=B$, that is, $K=K^x$.
Hence $x\in\N_{\Isom(\HH^2)}(K)=\Gamma$. This shows that $\Lambda\le\Gamma$, and therefore
\[
\N_{\Isom(\HH^2)}(L)\;=\;\Lambda\;=\;\Lambda\cap\Gamma\;=\;G .
\]
Finally, $L\le M\le K\le G^{+}$ and $K$ is torsion-free, so $L$ is a torsion-free subgroup of $G^{+}$ of
finite index in $K$; that is, $L$ is a surface group with the required properties. This completes the proof
of Theorem~\ref{thm:main}. \qed

\section{Abstract framework}
\label{sec:framework}

The proof of Theorem~\ref{thm:main} given in Section~\ref{sec:proof} consists of two parts of quite
different character. The first is a general framework, addressing the question:
\begin{quote}
For which pairs of groups $G\le A$ can one guarantee the existence of a subgroup $K\le G$, perhaps
subject to additional requirements, such that $\N_A(K)=G$?
\end{quote}
The second consists of facts specific to the case where $A=\Isom(\HH^2)$ and $G$ is an NEC group.
The purpose of this section is to distil and formalise the framework, so that it may be used in other
instances of the same nature. 
The arguments of this section largely follow the ideas of Section~\ref{sec:proof}, and a reader who has
followed Section~\ref{sec:proof} may skim the proofs. In Remark~\ref{ex:riemann}, we explain how
Theorem~\ref{thm:main} is recovered from the general statements.

\subsection{The setup and the conditions}
\label{ssec:conditions}

Let $A$ be a group, let $\FF$ be a family of subgroups of $A$, and let $\FFo$ be a subfamily of $\FF$. 
(In the situation of Theorem~\ref{thm:main} one takes $A=\Isom(\HH^2)$, lets $\FF$ be the family of 
NEC groups, and lets $\FFo$ be the subfamily consisting of torsion-free members of $\FF$.)
Consider the following four conditions on a triple
$(A,\FF,\FFo)$ as above.

\begin{itemize}
\item[\textbf{(A0)}] If $K\in\FFo$ and $L\le K$ is of finite index, then $L\in\FFo$;
moreover $K^{x}\in\FFo$ for every $x\in A$.

\item[\textbf{(A1)}] For every $K\in\FFo$ we have $\N_A(K)\in\FF$ and
$[\N_A(K):K]<\infty$.

\item[\textbf{(A2)}]  For every $G\in\FF$ and $K\in\FFo$ with $K\trianglelefteq G$
of finite index there is an integer $q=q(G,K)$ such that
\[
\bigl[\,\N_A(L):K\,\bigr]\;\le\;q
\qquad\text{for every $L\in\FFo$ with $L\trianglelefteq G$ and $[K:L]<\infty$.}
\]
If this holds for a particular pair $(G,K)$, we say that \emph{\textup{(A2)} holds for the pair $(G,K)$}.

\item[\textbf{(A3)}] There is a family $\Sfam$ of non-abelian finite
simple groups of arbitrarily large order such that the following holds. For every $G\in\FF$ and $K\in\FFo$ with
$K\trianglelefteq G$ of finite index there is $K_0\in\FFo$ with $K_0\le K$ of finite index and $K_0\trianglelefteq G$
such that there are $S\in\Sfam$ of arbitrarily large order, for each of
which there is a subgroup $M\trianglelefteq K_0$ with
\[
K_0/M\;\cong\;S \qquad\text{and}\qquad  \N_A(M) \cap \N_A(K_0)=K_0 .
\]
\end{itemize}

\begin{theorem}
\label{thm:abstract}
Suppose that $(A,\FF,\FFo)$ is a triple satisfying \textup{(A0)}, \textup{(A1)} and \textup{(A3)}. 
Let $G\in\FF$, let $K\trianglelefteq G$ be a member of $\FFo$ such that $[G:K] < \infty$, and let
$B=\N_A(K)$.
 Then there is
$L\in\FFo$, a subgroup of finite index in $K$, satisfying 
\[
\N_B(L)\;=\;G .
\]
If, in addition, \textup{(A2)} holds for the pair $(G,K)$, then $L$ as above can be found such that
\[
\N_A(L)\;=\;G .
\]
In both cases $L$ can be chosen so that, moreover,
\[
K_0/L\;\cong\;S^{\,t},\qquad t=[G:K_0],
\]
for some $K_0\in\FFo$ with $L\le K_0\le K$ and $K_0\trianglelefteq G$, and for some $S\in\Sfam$ of order
exceeding any prescribed bound.
\end{theorem}

\begin{proof}
Let $K_0\in\FFo$ be the subgroup provided by (A3) for the pair $(G,K)$, and set $\Gamma:=\N_A(K_0)$. Since
$K_0\trianglelefteq G$, every element of $G$ normalises $K_0$, whence
\begin{equation}
\label{eqn:GinGamma}
K_0\;\trianglelefteq\;\Gamma \qquad\text{and}\qquad G\;\le\;\Gamma .
\end{equation}
By (A1) we have $\Gamma\in\FF$ and $[\Gamma:K_0]<\infty$, so that every subgroup of $\Gamma$ containing $K_0$
is of finite index in $\Gamma$.

Put $r:=[K:K_0]$, a finite number, and set $c:=r$ if only (A0), (A1) and (A3) are assumed, and
$c:=r\,q(G,K)$ if (A2) holds for the pair $(G,K)$ as well, where $q(G,K)$ is the
integer provided by (A2) for the pair $(G,K)$. Since (A2) applies to $L=K$, we have $q(G,K)\ge1$, and so $r\le c$ in both cases.
By (A3), there exists $S\in\Sfam$ with $|S|>c!$, together with $M\trianglelefteq K_0$
satisfying $K_0/M\cong S$ and $\N_\Gamma(M)=K_0$. 
Recall that $m(S)$ denotes the smallest index of a proper subgroup of $S$ (see Section~\ref{sec:prelim}).
By considering the action of $S$ on the cosets of its subgroup of index $m(S)$, we see that $S$ embeds into the symmetric group $\Sym_{m(S)}$, implying that
\begin{equation}
\label{eqn:mSbig}
 m(S)!\; \ge \;|S| \; > \; c!\,, \qquad \text{ and therefore } \qquad m(S)\;>\;c .
\end{equation}

Set $L:=\Core_G(M)$, and apply Lemma~\ref{lem:main} to the chain $M\le K_0\le G\le\Gamma$.
We obtain
\begin{equation}
\label{eqn:fromdet}
\N_\Gamma(L)\;=\;G ,\qquad K_0/L\;\cong\;S^{\,t}\quad\text{with } t=[G:K_0] ,
\end{equation}
and $K_0/L$ is a minimal normal subgroup of $G/L$. Moreover $L\trianglelefteq G$ by construction, and
$[K_0:L]=|S|^{t}<\infty$, and therefore, by (A0), $L\in\FFo$. Since $K_0\in\FFo$ satisfies
$L\le K_0\le K$ and $K_0\trianglelefteq G$, and since $S\in\Sfam$ was only required to satisfy
$|S|>c!$, the second formula in \eqref{eqn:fromdet} also gives the final assertion of the theorem.

We first show that $\N_B(L)=G$. As $L\trianglelefteq G$ and $K\trianglelefteq G$, we have $G\le\N_A(L)$
and $G\le\N_A(K)=B$, whence $G\le\N_B(L)$. Conversely, let $x\in\N_B(L)$, so that $K^{x}=K$ and
$L^{x}=L$. Then $K_0^{x}\le K^{x}=K$ and $L=L^{x}\le K_0^{x}$, so that both $K_0$ and $K_0^{x}$ lie between
$L$ and $K$ and contain $L$ as a normal subgroup; hence
\[
E:=K/L,\qquad A_1:=K_0/L,\qquad A_2:=K_0^{x}/L
\]
are defined, with $A_1,A_2\le E$, and $E$ is finite because $[K:L]=[K:K_0]\,[K_0:L]=r\,|S|^{t}$. By
\eqref{eqn:fromdet} we have $A_1\cong S^{t}$, and conjugation by $x$ carries the pair $(K_0,L)$ to
$(K_0^{x},L)$, so that $A_2\cong A_1\cong S^{t}$ as well. Moreover
\[
[E:A_1]\;=\;[K:K_0]\;=\;r\;\le\;c
\qquad\text{and}\qquad
[E:A_2]\;=\;[K^{x}:K_0^{x}]\;=\;[K:K_0]\;=\;r\;\le\;c .
\]
By \eqref{eqn:mSbig} we may apply Lemma~\ref{lem:unique}, which gives $A_1=A_2$, that is, $K_0^{x}=K_0$.
Hence $x\in\N_A(K_0)=\Gamma$, and as $x$ normalises $L$, \eqref{eqn:fromdet} gives
$x\in\N_\Gamma(L)=G$. Therefore $\N_B(L)=G$, as claimed.

Suppose finally that (A2) holds for the pair $(G,K)$ as well. Put $\Lambda:=\N_A(L)$ and let
$x\in\Lambda$. Since $L\trianglelefteq G$ and $K_0\le G$, we have $K_0\le\Lambda$ as well as
 $K_0^{x}\le\Lambda^{x}=\Lambda$. Both $K_0$ and $K_0^{x}$ therefore
lie between $L$ and $\Lambda$, and contain $L$ as a normal subgroup, so that
\[
E:=\Lambda/L,\qquad A_1:=K_0/L,\qquad A_2:=K_0^{x}/L
\]
are defined, with $A_1,A_2\le E$. Since $L\in\FFo$, $L\trianglelefteq G$ and $[K:L]<\infty$, condition (A2) for
the pair $(G,K)$ gives $[\Lambda:K]\le q(G,K)$, and as $K\le G\le\Lambda$, we obtain
$[\Lambda:K_0]=[\Lambda:K]\,[K:K_0]\le r\,q(G,K)=c$; together with $[K_0:L]<\infty$ this shows that $E$ is finite.
By \eqref{eqn:fromdet} we have $A_1,A_2\cong S^{t}$. Moreover
\[
[E:A_2]\;=\;[E:A_1]\;=\;[\Lambda:K_0]\;\le\;c.
\]
By \eqref{eqn:mSbig} we may apply Lemma~\ref{lem:unique}, which gives $A_1=A_2$, that is, $K_0=K_0^{x}$.
Hence $x\in\N_A(K_0)=\Gamma$. As $x\in\Lambda$ was arbitrary, $\Lambda\le\Gamma$; and since every element of
$\Lambda$ normalises $L$, we conclude $\Lambda\le\N_\Gamma(L)=G$ by \eqref{eqn:fromdet}. The reverse
inclusion $G\le\Lambda$ holds because $L\trianglelefteq G$. Therefore $\N_A(L)=G$.
\end{proof}

\begin{remark}
\label{rem:abstractabundance}
As in the case of Theorem~\ref{thm:main}, the proof gives a little more than claimed in the theorem: the quotient $K_0/L$ is in
fact a \emph{minimal} normal subgroup of $G/L$. Note also that, $S$ being of
arbitrarily large order, there are infinitely many subgroups $L$ satisfying the conclusion of the theorem.
More precisely, the proof works for every $S\in\Sfam$ with $|S|>c!$ for which $K_0$ has a normal subgroup $M$ as in (A3).
Hence, if (A3) is established by exhibiting such an $M$ for all sufficiently large members of $\Sfam$, as is done for $\Sfam=\{\Alt_n\}$ in
Sections~\ref{sec:proof} and~\ref{sec:graphs}, then the conclusion holds with $S$ being any sufficiently large member of $\Sfam$.
\end{remark}

\subsection{A sufficient condition for \textup{(A3)}}
\label{ssec:A3suff}

In the case of Riemann surfaces, condition (A3) is verified by an asymptotic enumeration of epimorphisms 
from a Fuchsian group to the alternating and symmetric groups, and
it will be verified again in Section~\ref{sec:graphs} in the context of graphs by a much older enumerative result of Dixon. 
We isolate here what bounds in these enumeration results were used to imply condition (A3), so that 
(A3) may in applications be established by enumerative facts alone.

Throughout this subsection, $S$ will denote a non-abelian finite simple group. For a prime $p$,
we write
\begin{equation}
\label{eq:ESp}
\cE(S,p)\;:=\;\{\,S\times C_p\,\}\;\cup\;\{\,X:\ \Inn(S)\le X\le\Aut(S),\ [X:\Inn(S)]=p\,\}
\end{equation}
for a set of groups which contains, up to isomorphism and possibly with repetitions, every extension of $S$
by a group of order $p$. Indeed, by
Lemma~\ref{lem:extgen}, every finite group $E$ with a normal subgroup $S_0\cong S$ such that $E/S_0\cong C_p$ is
isomorphic to a member of $\cE(S,p)$. Moreover, the members of the second set in \eqref{eq:ESp} are in bijective
correspondence with the subgroups of order $p$ of $\Out(S)$, and hence
\[
|\cE(S,p)|\;\le\;1+|\Out(S)| .
\]

The next lemma shows that condition (A3) is implied by a purely enumerative condition on the triple
$(A,\FF,\FFo)$, which we now state. In it, and throughout the rest of this subsection, the symbol $o(1)$
refers to a quantity depending on $S\in \Sfam$ which tends to $0$ as $|S| \to \infty$.

\begin{itemize}
\item[\textbf{(A3$'$)}]  There is a family $\Sfam$ of non-abelian finite simple
groups of arbitrarily large order such that the following holds. 
For all $G\in\FF$ and $K\in\FFo$ with
$K\trianglelefteq G$ of finite index there exist a finitely generated $K_0\in\FFo$ satisfying $K_0 \le K$, $[K:K_0] < \infty$, $K_0\trianglelefteq G$,
and real numbers $\alpha>\beta\ge0$, such that:
\begin{enumerate}
\item[\emph{(i)}] $\bigl|\Epi(K_0,S)\bigr|\;\ge\;|S|^{\,\alpha-o(1)}$ for $S\in\Sfam$;
\item[\emph{(ii)}] $\bigl|\Hom(\Lambda,X)\bigr|\;\le\;|S|^{\,\beta+o(1)}$ for every $\Lambda$ such that
$K_0<\Lambda\le\N_A(K_0)$ with  the index $p:=[\Lambda:K_0]$ being prime, and every $X\in\cE(S,p)$, where the
term $o(1)$ depends only on $S$, and not on $\Lambda$ or $X$.
\end{enumerate}
\end{itemize}

\begin{lemma}
\label{lem:A3suff}
Let $(A,\FF,\FFo)$ be a triple satisfying \textup{(A1)}. If $(A,\FF,\FFo)$ satisfies \textup{(A3$'$)}, then
it satisfies \textup{(A3)}, with the same family $\Sfam$.
\end{lemma}

\begin{remark}
The proof follows that of Theorem~\ref{thm:master} closely, with the estimates of Liebeck and Shalev
replaced by assumptions~(i) and~(ii) of (A3$'$).
\end{remark}

\begin{proof}
Throughout the proof, we will use the fact that
$|\Aut(S)|=|S|^{1+o(1)}$ and $|\Out(S)|=|S|^{o(1)}$ as $|S|\to\infty$.
This is clearly true for the only family of non-abelian finite simple groups that we will work with in this paper, namely for $\Sfam = \{\Alt_n : n \ge 5\}$,
 but holds in general, as can be easily derived from the classification of finite simple groups.

Let $G\in\FF$ and $K\in\FFo$ with $K\trianglelefteq G$ of finite index, and let $K_0\in\FFo$ and $\alpha>\beta\ge0$ be
as provided by (A3$'$) for the pair $(G,K)$. Put $\Gamma:=\N_A(K_0)$. Then $K_0\trianglelefteq\Gamma$, by the
definition of the normaliser, and $[\Gamma:K_0]<\infty$ by (A1); so $K_0$ is a normal subgroup of $\Gamma$ of
finite index. As $K_0$ is of finite index in $K$ and normal in $G$, what remains to prove in order to see that (A3) 
is fulfilled is that, for members $S\in\Sfam$ of arbitrarily large order, there exists a
subgroup $M\trianglelefteq K_0$ with
\[
K_0/M\;\cong\;S \qquad\text{and}\qquad \N_\Gamma(M)\;=\;K_0 .
\]
We shall produce such an $M$. Since $G$ and $K$ are arbitrary, this establishes (A3).

Let $\cK_S:=\{M\trianglelefteq K_0:\ K_0/M\cong S\}$. We shall in fact show that almost every member of
$\cK_S$ is as required, in the sense that
\begin{equation}
\label{eqn:A3prop}
\frac{\bigl|\{M\in\cK_S:\ \N_\Gamma(M)\ne K_0\}\bigr|}{|\cK_S|}\;\longrightarrow\;0
\qquad \text{as } |S|\to\infty,\>  S\in \Sfam.
\end{equation}

 By Lemma~\ref{lem:Epi} and assumption (i), we see that
\begin{equation}
\label{eqn:A3lower}
|\cK_S|\;=\;\frac{|\Epi(K_0,S)|}{|\Aut(S)|}\;\ge\;|S|^{\,\alpha-1-o(1)} .
\end{equation}

Write $Q:=\Gamma/K_0$, a finite group, and let $\cP^{*}$ be the set of all groups $\Lambda$ with
$K_0<\Lambda\le\Gamma$ such that $[\Lambda:K_0]$ is a prime. By the correspondence theorem, $\cP^{*}$ is in
bijection with the set of subgroups of prime order of $Q$, and therefore
\begin{equation}
\label{eq:cPstar}
|\cP^{*}| \> \le \> |Q| \> = \> [\Gamma:K_0].
\end{equation}
Further, for each $\Lambda \in \cP^*$  and $S\in \Sfam$, write 
\[
\cK_S(\Lambda):=\{M\in\cK_S: M\trianglelefteq\Lambda\}.
\]

Let now $M\in \cK_S$. Suppose that $\N_\Gamma(M)\not = K_0$. Since, by definition of $\cK_S$, 
$K_0\le \N_\Gamma(M)$, it follows that there exists $\Lambda$ such that $K_0<\Lambda\le \N_\Gamma(M)$ with $[\Lambda:K_0]$ prime.
In particular,
 $\Lambda\in \cP^*$ and $M\in \cK_S(\Lambda)$. Conversely, if $M\in \cK_S(\Lambda)$ for some
$\Lambda \in \cP^*$, then $\Lambda\le \N_\Gamma(M)$ while $K_0<\Lambda$, and thus $\N_\Gamma(M)\not = K_0$.
We conclude that
\begin{equation}
\label{eqn:A3union0}
\{M\in\cK_S:\ \N_\Gamma(M)\ne K_0\}\>\>=\>\> \bigcup_{\Lambda\in\cP^{*}}\cK_S(\Lambda),
\end{equation}
and therefore
\begin{equation}
\label{eqn:A3union}
\bigl|\{M\in\cK_S:\ \N_\Gamma(M)\ne K_0\}\bigr|\;\le\;\sum_{\Lambda\in\cP^{*}}\bigl|\cK_S(\Lambda)\bigr| .
\end{equation}

Fix $\Lambda\in\cP^{*}$ and put $p:=[\Lambda:K_0]$. For $M\in\cK_S(\Lambda)$ the quotient
$E:=\Lambda/M$ has the normal subgroup $K_0/M\cong S$ with $E/(K_0/M)\cong C_p$, so $E$ is isomorphic to a member
of $\cE(S,p)$ by Lemma~\ref{lem:extgen}. Hence
\[
\cK_S(\Lambda)\;\subseteq\;\bigcup_{X\in\cE(S,p)}\{\,N\trianglelefteq\Lambda:\ \Lambda/N\cong X\,\} ,
\]
whence, by Lemma~\ref{lem:Epi},
Lemma~\ref{lem:extgen} and (ii),
\begin{equation}
\label{eqn:A3upper}
\begin{split}
\bigl|\cK_S(\Lambda)\bigr|
&\;\le\;\sum_{X\in\cE(S,p)}\frac{|\Epi(\Lambda,X)|}{|\Aut(X)|}
\;\le\;\frac{1}{|S|}\sum_{X\in\cE(S,p)}\bigl|\Hom(\Lambda,X)\bigr|\\
&\;\le\;\frac{\bigl(1+|\Out(S)|\bigr)\,|S|^{\,\beta+o(1)}}{|S|}
\;=\;|S|^{\,\beta-1+o(1)} .
\end{split}
\end{equation}

Observe that since $\Gamma$ and $K_0$ are fixed, the index $[\Gamma:K_0]$ is a constant with respect to $|S|$ as $S$ ranges over $\Sfam$, allowing us to write $|Q| = |S|^{o(1)}$.
Now, summing \eqref{eqn:A3upper} over $\Lambda\in\cP^{*}$ and combining the result with
\eqref{eqn:A3union} and \eqref{eq:cPstar}, we obtain
\begin{equation}
\label{eqn:A3bad}
\bigl|\{M\in\cK_S:\ \N_\Gamma(M)\ne K_0\}\bigr|
\;\le\;\sum_{\Lambda\in\cP^{*}}\bigl|\cK_S(\Lambda)\bigr|
\;\le\;|Q|\cdot|S|^{\,\beta-1+o(1)}
\;=\;|S|^{\,\beta-1+o(1)} .
\end{equation}

Dividing \eqref{eqn:A3bad} by \eqref{eqn:A3lower} now gives
\begin{equation}
\label{eqn:A3ratio}
\frac{\bigl|\{M\in\cK_S:\ \N_\Gamma(M)\ne K_0\}\bigr|}{|\cK_S|}
\;\le\;\frac{|S|^{\,\beta-1+o(1)}}{|S|^{\,\alpha-1-o(1)}}
\;=\;|S|^{\,\beta-\alpha+o(1)}.
\end{equation}

Note that $\cK_S\ne\emptyset$ for all sufficiently large $|S|$: indeed $\alpha>\beta\ge0$, so that
assumption (i) yields $|\Epi(K_0,S)|\ge|S|^{\,\alpha-o(1)}>1$. For such $S$ the left-hand side of
\eqref{eqn:A3ratio} is therefore defined, and as the exponent on the right-hand side is negative, it is
smaller than $1$ and tends to $0$. This proves \eqref{eqn:A3prop}, and shows in particular that for every
sufficiently large $|S|$ some $M\in\cK_S$ satisfies $\N_\Gamma(M)=K_0$. As observed above, (A3) follows.
\end{proof}

\begin{remark}
\label{ex:riemann}
Let $A=\Isom(\HH^2)$, let $\FF$ be the family of NEC groups, let $\FFo$ be the family of
torsion-free ones, and let $\Sfam=\{\Alt_n\}_{n\ge5}$. Then (A0)--(A2) and (A3$'$) hold. Indeed, (A0)
follows from
Fact~\ref{fact:RH}, a finite-index subgroup of an NEC group being an NEC group, and torsion-freeness being
inherited by subgroups and preserved by conjugation. Condition (A1) is Fact~\ref{fact:discreteN}. For (A2),
Fact~\ref{fact:Siegel} shows that any NEC group containing $K$ does so with index at most $84\,\mu(K)$, and
$\N_A(L)$ is an NEC group containing $K$ whenever $L\trianglelefteq G$ has finite index in $K$; so
$q:=\lceil 84\,\mu(K)\rceil$ will do.

Finally, for (A3$'$), the subgroup $K_0$ is supplied by Lemma~\ref{lem:red} (where it is denoted
$\tilde K$): it is a surface group of genus $\tg$, and thus of measure $\mu(K_0)=2\tg-2>1$.
Facts~\ref{fact:EpiHom} and \ref{fact:zeta} give $|\Epi(K_0,\Alt_n)|=(n!)^{\mu(K_0)+1+o(1)}$, so that (i)
holds with $\alpha=\mu(K_0)+1$; and the estimate \eqref{eqn:upper} gives $|\Hom(\Lambda,\Sym_n)|\le
(n!)^{\mu(\Lambda)+\frac32+o(1)}$, where $\mu(\Lambda)=\mu(K_0)/p\le\mu(K_0)/2$ by Fact~\ref{fact:RH}, so
that (ii) holds with $\beta=\frac{\mu(K_0)}{2}+\frac32$. For the members $X\in\cE(\Alt_n,p)$ other than
$\Sym_n$, that is, for $X\cong\Alt_n\times C_p$, one uses in addition that
$|\Hom(\Lambda,\Alt_n\times C_p)|=|\Hom(\Lambda,\Alt_n)|\cdot|\Hom(\Lambda,C_p)|$, that
$|\Hom(\Lambda,\Alt_n)|\le|\Hom(\Lambda,\Sym_n)|$ as in \eqref{eqn:upper}, and that $\Lambda$, being
finitely generated, admits at most $(n!)^{o(1)}$ homomorphisms to $C_p$. The gap $\beta<\alpha$ holds
because $\mu(K_0)>1$, and Lemma~\ref{lem:A3suff} then yields (A3).

Theorem~\ref{thm:abstract} therefore yields Theorem~\ref{thm:main}: for a given $K\le G$, apply it to the pair $(G,K')$ with $K':=\Core_G(K^{+})$,
which lies in $\FFo$ and is normal in $G$, and note that the resulting $L$ lies in $K'\le K^{+}$. 
\end{remark}

\section{Graphs of prescribed symmetry type}
\label{sec:graphs}

We now turn from compact Riemann surfaces to finite graphs, and consider the following question.
\begin{question}
\label{q:graphs}
Given a finite graph $Y$ and $H\le\Aut(Y)$, does there exist
 a regular covering projection $\wp\colon\tilde Y\to Y$ with $\tilde Y$ finite such that $H$ is the
largest subgroup of $\Aut(Y)$ that lifts along $\wp$, and possibly, such that 
every automorphism of $\tilde Y$ projects along $\wp$?
\end{question}
Precisely this question was considered and partially answered by the author and Spiga in \cite{PotocnikSpiga},
where the first part of the question was answered affirmatively for graphs $Y$ such that $\Aut(Y)$ acts faithfully
on the first homology group of $Y$, and the second part under the additional assumptions
that $Y$ be $H$-{\em arc-transitive} and that the permutation group induced by a vertex-stabiliser $H_v$ on
the neighbourhood of $v$ be {\em strongly graph-restrictive} (a somewhat technical property, which is recalled in
Remark~\ref{rem:graphrestrictive}). A careful analysis of the proof in \cite{PotocnikSpiga}
reveals  that the sole role of these additional assumptions  was to ensure that condition (A2) of Section~\ref{ssec:conditions} holds.

In this section, we demonstrate how the machinery developed in Section~\ref{sec:framework} applies
to the category of finite graphs, and prove a variant of the results of~\cite{PotocnikSpiga}, announced in Theorem~\ref{thm:graphsintro}.

Throughout this section, graphs are understood as in~\cite{PotocnikSpiga} and~\cite[\S I.2.1]{Serre}. Thus a graph has a set 
of vertices and a set of darts, every dart has a tail (a vertex) and an inverse dart (with a dart and its inverse forming an edge), and no dart is its own inverse (that is, there are no semiedges). 
Loops and multiple edges are allowed, the {\em valency} of a vertex is the number of darts with the vertex as the tail (so that a loop contributes $2$), 
the {\em neighbourhood} $Y(v)$ of a vertex $v$ of a graph $Y$ is the set of darts with tail $v$, and an automorphism is a permutation 
of the vertices and the darts that preserves these incidences. A {\em cycle} is a connected graph all of whose vertices have valency $2$. The {\em Betti number} of a finite graph $Y$ with $c$ components is $|\E(Y)|-|\V(Y)|+c$. 

Let us explain our setup in more detail. Suppose we are given a finite connected graph $Y$
of minimum valency at least $2$, not isomorphic to a cycle.
 In the spirit of Bass--Serre theory, there exists the universal covering
projection $\wp \colon \cT \to Y$ from a tree $\cT$ of finite maximum valency onto $Y$. 
By our assumptions on $Y$, $\cT$ has minimum valency at least $2$
and finite maximum valency at least $3$.

The {\em deck group}
$K$ of $\wp$ preserves each fibre of $\wp$ and acts transitively on it, while the stabiliser $K_x$ is
trivial for every vertex and every edge $x$ of $\cT$.
 The graph $Y$ is isomorphic to the quotient $\cT/K$, allowing us to
 identify $Y$ with $\cT/K$.
 By a theorem of Serre~\cite[\S I.3.3, Thm.~4]{Serre}, $K$ is a free group, and \cite[\S I.3.3, Thm.~4'(b)]{Serre} implies
 the well-known fact that its rank is $|\E(Y)| - |\V(Y)| +1$.

Recall that $\Aut(\cT)$, equipped with the topology of pointwise convergence, becomes
a totally disconnected locally compact topological group, and a subgroup
 $G\le \Aut(\cT)$ is discrete in this topology if and only if all the vertex-stabilisers $G_v$, $v\in \V(\cT)$, are finite, 
 and is {\em cocompact} (in the sense that the quotient graph $\cT/G$, viewed as a topological space, is compact) if and only if it has only finitely many orbits on the vertices of $\cT$. 
 In particular, the deck group $K$ is cocompact.
 Every finite group acting on a tree fixes a vertex or inverts an edge, as it must stabilise the smallest subtree containing any of its orbits, and hence it fixes the centre of that subtree 
 (which is a vertex or an edge). It follows that a discrete subgroup of $\Aut(\cT)$ acts freely (that is,
semiregularly) on the vertices and on the edges of $\cT$ if and only if it is torsion-free.

 Now let $H \le \Aut(Y)$. Then $H$ {\em lifts} along the universal covering projection $\wp$ to some subgroup $G \le \Aut(\cT)$
 containing $K$, and the quotient group $G/K$ (in its natural action on $\cT/K = Y$) is equal to $H$.
Since the stabiliser $G_v$ of a vertex $v\in \V(\cT)$ is isomorphic to the stabiliser $H_{\wp(v)}$,
it is finite, and therefore, $G$ is discrete. Moreover, since $K$ is cocompact, so is $G$.
Furthermore the full automorphism group $\Aut(Y)$ lifts to the normaliser $\N_{\Aut(\cT)}(K)$,
and thus $\Aut(Y) \cong \N_{\Aut(\cT)}(K)/K$.

 Conversely, suppose that $K\le \Aut(\cT)$ is a discrete cocompact torsion-free subgroup of $\Aut(\cT)$.
 Then $\cT/K$ is a finite graph, $\wp_K \colon \cT \to \cT/K$ is the universal covering projection with $K$ as its deck group, 
  $\N_{\Aut(\cT)}(K)$ is a discrete cocompact subgroup of $\Aut(\cT)$, and  $\Aut(\cT/K)  \cong  \N_{\Aut(\cT)}(K)/K$.

Finally, let $K$ be as above and let $L\trianglelefteq K$ be of finite index. Then $L$ is also a discrete cocompact torsion-free subgroup 
of $\Aut(\cT)$ and the mapping $\wp_{K/L} \colon \cT/L \to \cT/K$, defined by $\wp_{K/L}: \wp_L(x) \mapsto \wp_K(x)$ for every vertex and every dart $x$ of $\cT$,
is a regular covering projection of finite graphs with $K/L$ being the deck group.
Moreover, every regular covering projection $\tY \to Y$ with $\tY$ finite and connected can be obtained in such a way for some such $L$.
A subgroup $G/K \le \Aut(\cT/K)$, where $K\trianglelefteq G \le \N_{\Aut(\cT)}(K)$,
 lifts along $\wp_{K/L}$ if and only if $L \trianglelefteq G$, in which case its lift is $G/L$. In particular,
 $\Aut(\cT/L)$ is the lift of $G/K$ along $\wp_{K/L}$ if and only if $\N_{\Aut(\cT)}(L) = G$.

Now, let $\cT$ be a tree of finite maximum valency at least $3$
 and minimum valency at least $2$, and let $A=\Aut(\cT)$. Further, let
\begin{align*}
\FF \;&=\; \{\Lambda:\ \Lambda \text{ a discrete cocompact subgroup of } A\}, \\
\FFo \;&=\; \{\Lambda \in \FF:\ \Lambda \text{ torsion-free}\}.
\end{align*}
In this setup, Question~\ref{q:graphs} translates into the following:

\begin{quote}
Given $G\in \FF$ and  $K\in \FFo$ with $K\trianglelefteq G$, does there exist $L\in \FFo$, $L\le K$,
such that $\N_B(L) = G$ where $B:=\N_A(K)$, and possibly, such that $\N_A(L) = G$?
\end{quote}
Note that this is now a question that fits into the framework of Theorem~\ref{thm:abstract}. Indeed, as we show below, in this setup the triple $(A,\FF,\FFo)$
satisfies conditions (A0), (A1) and (A3). Condition (A2), however, will be deduced, for the relevant pair,
from the hypothesis of Theorem~\ref{thm:graphs}(ii).
 
In our analysis, we will need the following auxiliary result, which follows from Bass--Serre theory,
in particular, from the structure theorem \cite[\S I.5.4, Thm.~13]{Serre}. Its parts are versions of well-known facts,
and we include the proofs for the sake of completeness. Part (ii) is an instance of the Riemann--Hurwitz formula for graphs
(see, for example,~\cite{MednykhRH}), applied to the action of the group $\Lambda/K$ of order $p$ on the finite
graph $\cT/K$. Part (iii) is a variant of the structure theorem of Dyer and Scott~\cite{DyerScott}, which
states that a group containing a free normal subgroup of prime index $p$ is a free product of a free group and of
groups of the form $C_p\times F$ with $F$ free (see also~\cite[Thm.~1]{KPS73}).
 In comparison with~\cite{DyerScott}, the  new feature of part (iii) is the interpretation
of the number and the ranks of the free factors through the invariants $r$, $m_j$ and $b-b_p$ of the graphs
$Z$ and $Z_p$.

\begin{lemma}
\label{lem:graphZ}
Let $\cT$ be a tree of finite maximum valency at least $3$ and minimum valency at least $2$, let $K$ be a discrete cocompact torsion-free
subgroup of $\Aut(\cT)$, that is, a member of $\FFo$ for $A=\Aut(\cT)$, let $\rho$ be the rank of $K$, and let $\Lambda\le\Aut(\cT)$ contain $K$ as a
normal subgroup of prime index $p$ and act on $\cT$ without inversions.
Let $Z:=\cT/\Lambda$ be the corresponding quotient graph, let $Z_p$ be the subgraph of $Z$ formed by the images of those vertices and edges of $\cT$ that have a non-trivial
stabiliser in $\Lambda$, let $r$ be the number of components of $Z_p$, and let $b$ and $b_p$ be the Betti numbers of
$Z$ and $Z_p$, respectively (if $\Lambda$ is torsion-free, then $Z_p$ is empty, and $r=b_p=0$). Then the following hold.
\begin{enumerate}
\item[\emph{(i)}] $b\ge b_p$, and $b>b_p$ if $r=1$.
\item[\emph{(ii)}] $\rho=1+p(b-1)+(p-1)(r-b_p)$.
\item[\emph{(iii)}] Let $m_1,\dots,m_r$ be the Betti numbers of the components of $Z_p$, so that $m_1+\dots+m_r=b_p$. Then
\[
\Lambda\;\cong\;F_{b-b_p}*\bigl(C_p\times F_{m_1}\bigr)*\cdots*\bigl(C_p\times F_{m_r}\bigr),
\]
where $F_k$ denotes the free group of rank $k$ and $C_p$ the cyclic group of order $p$.
\end{enumerate}
\end{lemma}

\begin{proof}
By the discussion above, $K$ acts freely on $\cT$, the quotient $\cT/K$ is a finite graph, and $\rho=|\E(\cT/K)|-|\V(\cT/K)|+1$.
In particular, $Z$ is finite, being a quotient of $\cT/K$ by the subgroup $\Lambda/K \le \Aut(\cT/K)$ of order $p$.
 Since $K$ acts freely and $[\Lambda:K]=p$, every vertex stabiliser and
every edge stabiliser in $\Lambda$ meets $K$ trivially, and hence has order $1$ or $p$. Moreover, as $\Lambda$ acts without inversions,
the stabiliser of an edge fixes both of its endvertices, and so $Z_p$ is indeed a subgraph of $Z$ (that is, every edge of $Z$ that is included in $Z_p$
also has its endvertices included in $Z_p$).

To prove (i), contract each component of $Z_p$ to a vertex, possibly creating new loops and parallel edges.
 The resulting graph $\bar Z$ is connected and has $|\E(Z)|-|\E(Z_p)|$ edges
and $|\V(Z)|-|\V(Z_p)|+r$ vertices, implying that its Betti number is $b-b_p$. In particular, $b\ge b_p$. Suppose now that $r=1$ and
$b=b_p$. Then the Betti number of $\bar Z$ is $0$, and therefore $\bar Z$ is a tree. If $\bar Z$ has no edges, 
then $Z=Z_p$, and so the stabiliser $\Lambda_\omega$ of every vertex or edge $\omega$ of $\cT$ has order $p$.
 For an edge $e$ of $\cT$ with endvertices $u$ and $w$, we then have $\Lambda_e\le\Lambda_u\cap\Lambda_w$, where all three
groups have order $p$, and thus $\Lambda_u=\Lambda_e=\Lambda_w$. By connectivity of $\cT$, all vertex stabilisers in $\Lambda$ coincide,
and therefore a non-trivial subgroup of $\Lambda$ fixes every vertex of $\cT$, which is impossible as $\Lambda\le\Aut(\cT)$.
We may thus assume that $\bar Z$ has at least one edge, and hence at least two vertices of valency $1$. One of them, say $u$, is not the
vertex obtained by contracting $Z_p$. Then $u$ is a vertex of $Z$ not lying in $Z_p$, so that no edge of $Z_p$ is incident with $u$, and
the valency of $u$ in $Z$ equals its valency in $\bar Z$, namely $1$. On the other hand, a vertex $\tilde u$ of $\cT$ above $u$ has a
trivial stabiliser in $\Lambda$, and so the quotient projection $\cT\to Z$ maps the darts with tail $\tilde u$ bijectively onto the darts
with tail $u$. Hence $\tilde u$ has valency $1$ in $\cT$, which is a contradiction, and (i) follows.

To prove (ii), let $\omega$ be a vertex or an edge of $\cT$. As $K$ is normal in $\Lambda$, the group $\Lambda$ permutes transitively the
$K$-orbits contained in the $\Lambda$-orbit of $\omega$, and the stabiliser of the $K$-orbit of $\omega$ in this action is $K\Lambda_\omega$. Therefore
the $\Lambda$-orbit of $\omega$ is the union of $[\Lambda:K\Lambda_\omega]$ orbits of $K$, that is, of $p$ orbits if $\Lambda_\omega=1$, and of a single
orbit if $|\Lambda_\omega|=p$. Let $v_1$ and $v_p$ denote the numbers of vertices of $Z$, and $e_1$ and $e_p$ the numbers of edges of $Z$,
whose preimages in $\cT$ have stabilisers of order $1$ and $p$, respectively. Note that $v_p$ and $e_p$ are the numbers of vertices and edges of $Z_p$,
 while $v_1$ and $e_1$ count vertices and edges in $Z$ that are outside $Z_p$. Then $\cT/K$ has $pv_1+v_p$ vertices and $pe_1+e_p$ edges,
and so
\[
\rho-1\;=\;p\,(e_1-v_1)+(e_p-v_p). \eqno{(*)}
\]
By the definitions of the Betti numbers $b$ and $b_p$ of $Z$ and $Z_p$, we see that
$(e_1+e_p)-(v_1+v_p)=b-1$ and $e_p-v_p=b_p-r$. Therefore, $e_1-v_1=(b-1)-(b_p-r)$, and substituting this into formula $(*)$
 yields (ii).

To prove (iii), recall that, by the structure theorem of Bass--Serre theory~\cite[\S I.5.4, Thm.~13]{Serre}, $\Lambda$ is the fundamental group
of a graph of groups with underlying graph $Z$, in which the group at a vertex or an edge of $Z$ is the stabiliser
in $\Lambda$ of a suitable lift of it to $\cT$. In our case these groups have order $p$ on $Z_p$ and are trivial
elsewhere, and the group at an edge of $Z_p$ coincides with the groups at both of its endvertices. Contracting a
spanning tree of each component of $Z_p$ therefore does not change the fundamental group, and it turns the $j$-th
component of $Z_p$ into a single vertex with group $\langle x_j\rangle$ of order $p$, carrying $m_j$ loops, each
with group $\langle x_j\rangle$. Each of these loops contributes a generator $t$ subject to the relation
$tx_jt^{-1}=x_j^{c}$, for some integer $c$.
Since $x_j$ fixes a vertex of $\cT$ and $K$ acts freely, we have $x_j\notin K$,
and as $\langle x_j\rangle$ has prime order $p$, this implies that $K\cap\langle x_j\rangle=1$. On the other hand,
$\Lambda/K$ is abelian, and so $x_j^{c-1}=tx_jt^{-1}x_j^{-1}\in K\cap\langle x_j\rangle$. Therefore $x_j^{c-1}=1$,
that is, $c\equiv1\pmod p$, and $t$ commutes with $x_j$. Hence the $j$-th component of $Z_p$ contributes a free factor $C_p\times F_{m_j}$. The remaining edges
have trivial groups and form the graph $\bar Z$ from the proof of (i), whose Betti number is $b-b_p$, and so
they contribute a free factor $F_{b-b_p}$. This completes the proof.
\end{proof}

We will now prove a bound on the number of homomorphisms from $\Lambda$ to $\Sym_n$, which is the main step in the
verification of condition (A3$'$). By Lemma~\ref{lem:graphZ}(iii), $\Lambda$ is generated
by $r$ elements of order $p$ and by $b$ further elements. Roughly speaking, each of the former has about $(n!)^{1-1/p}$ possible
images in $\Sym_n$, and each of the latter about $n!$ possible images. However, $b_p$ of the latter are forced to commute with one
of the former, and taking this into account gives an exponent that is smaller than $\rho$ by at least $\frac12$.

\begin{lemma}
\label{lem:graphupper}
Let $\cT$ be a tree of finite maximum valency at least $3$ and minimum valency at least $2$, let $K$ be a discrete cocompact
torsion-free subgroup of $\Aut(\cT)$, let $\rho$ be the rank of $K$, and let $\Lambda\le\Aut(\cT)$ contain $K$ as a normal subgroup of
prime index $p$. Then, as $n\to\infty$,
\[
\bigl|\Hom(\Lambda,\Sym_n)\bigr|\;\le\;(n!)^{\,\rho-\frac12+o(1)} .
\]
Moreover, the triple $(A,\FF,\FFo)$ with $A=\Aut(\cT)$ satisfies condition \textup{(A3$'$)} with $\Sfam=\{\Alt_n\}_{n\ge5}$.
\end{lemma}

\begin{proof}
We first prove the displayed bound, which depends only on the groups $K$ and $\Lambda$.
If some element of $\Lambda$ inverts an edge, we replace $\cT$ by its barycentric subdivision. This does not affect the hypotheses
(the new vertices have valency $2$, and $K$ still acts freely with finite quotient), and $\Lambda$ acts on the subdivision without
inversions. We may thus assume that $\Lambda$ acts on $\cT$ without inversions, and we use the notation of Lemma~\ref{lem:graphZ}.
Note also that $\rho\ge2$. Since $\cT\to\cT/K$ is a covering projection, the finite graph $\cT/K$ has minimum valency at least $2$
and a vertex of valency at least $3$. Counting darts, we thus obtain $2|\E(\cT/K)|>2|\V(\cT/K)|$, and hence
$\rho=|\E(\cT/K)|-|\V(\cT/K)|+1\ge2$.

Next, we count the homomorphisms. By Lemma~\ref{lem:graphZ}(iii), we may identify $\Lambda$ with the free product of a free group of rank $b-b_p$ and the groups
$C_p\times F_{m_j}$, $1\le j\le r$, where $m_j$ is the Betti number of the $j$-th component of $Z_p$. A homomorphism
$\phi\colon\Lambda\to\Sym_n$ is thus determined by the images of the $b-b_p$ free generators, which are arbitrary, and by the
restrictions of $\phi$ to the factors $C_p\times F_{m_j}$. Such a restriction is determined by the image $\xi_j$ of a generator of
$C_p$, which is an arbitrary permutation with $\xi_j^{p}=1$, and by the images of the $m_j$ free generators of $F_{m_j}$, which are
arbitrary elements of $\C_{\Sym_n}(\xi_j)$. Therefore
\[
\bigl|\Hom(\Lambda,\Sym_n)\bigr|\;=\;(n!)^{\,b-b_p}\cdot\prod_{j=1}^{r}\sigma_{m_j},
\qquad\text{where}\quad \sigma_m:=\sum_{\xi\in\Sym_n,\ \xi^{p}=1}\bigl|\C_{\Sym_n}(\xi)\bigr|^{m}.
\]
By Lemma~\ref{lem:elem}(ii), we have $\sigma_m\le(n!)^{m+o(1)}$ for every $m\ge1$, while $\sigma_0$ is the number $A_{n,p}$
of elements $\xi$ with $\xi^p=1$, so that $\sigma_0\le(n!)^{1-\frac1p+o(1)}$ by Lemma~\ref{lem:elem}(i). Let $r_0$ be the number of indices $j$ with $m_j=0$, that is, the number of components of $Z_p$
that are trees. Since $\sum_j m_j=b_p$, the factors with $m_j\ge1$ contribute $(n!)^{b_p+o(1)}$ in total, and we conclude that
\begin{equation}
\label{eqn:graphE}
\bigl|\Hom(\Lambda,\Sym_n)\bigr|\;\le\;(n!)^{\,\varepsilon+o(1)},\qquad \varepsilon:=b+r_0\Bigl(1-\frac1p\Bigr).
\end{equation}

It remains to show that $\rho-\varepsilon\ge\frac12$. Put $u:=b-b_p$, $v:=r-r_0$ and $w:=r_0$. These are integers, $u\ge0$ by
Lemma~\ref{lem:graphZ}(i), and clearly $v,w\ge0$. A direct computation using Lemma~\ref{lem:graphZ}(ii) gives
\begin{equation}
\label{eqn:graphgap}
\rho-\varepsilon\;=\;(p-1)\,\delta,\qquad\text{where}\quad \delta\;:=\;u+v+w\Bigl(1-\frac1p\Bigr)-1 .
\end{equation}
Since $p\delta$ is an integer, it suffices to show that $\delta>0$, for then $\delta\ge\frac1p$ and
$\rho-\varepsilon\ge(p-1)/p\ge\frac12$.

If $r=0$, then $b_p=0$, $v=w=0$ and $\delta=b-1$, and Lemma~\ref{lem:graphZ}(ii) gives $\rho-1=p(b-1)$. As $\rho\ge2$, we have
$b\ge2$, and so $\delta\ge1$.

If $r=1$, then $u\ge1$ by Lemma~\ref{lem:graphZ}(i) and $v+w=1$, so that $\delta\ge u-\frac1p>0$.

Finally, let $r\ge2$. Then $v+w(1-\frac1p)\ge r(1-\frac1p)\ge\frac r2\ge1$, and so $\delta\ge u\ge0$. Moreover, if $\delta=0$, then
equality holds throughout, and thus $u=v=0$, $p=2$ and $r=2$. But then $r_0=2$, so that $m_1=m_2=0$, $b_p=0$ and $b=u+b_p=0$, and
Lemma~\ref{lem:graphZ}(ii) gives $\rho=1-2+2=1$, contradicting $\rho\ge2$. Hence $\delta>0$ in all cases, and the displayed bound follows
from \eqref{eqn:graphE}.

We now verify (A3$'$). Let $G\in\FF$, let $K\in\FFo$ be a normal subgroup of $G$ of finite index, and let $\rho$ be the
rank of $K$. The argument in the first paragraph of the proof uses only the group $K$, and shows that $\rho\ge2$. We show
that conditions (i) and (ii) of (A3$'$) hold for $\Sfam=\{\Alt_n\}_{n\ge5}$ with $K_0:=K$, $\alpha:=\rho$ and
$\beta:=\rho-\frac12$. Note that $\alpha>\beta\ge0$.

For (i), recall that $K$ is free of rank $\rho$, so that $|\Hom(K,\Alt_n)|=|\Alt_n|^{\rho}$, and that a homomorphism
$K\to\Alt_n$ is surjective as soon as the images of two fixed free generators of $K$ generate $\Alt_n$. By a theorem of
Dixon~\cite{Dixon}, two elements of $\Alt_n$ chosen uniformly at random generate $\Alt_n$ with probability tending to $1$ as
$n\to\infty$. Hence $|\Epi(K,\Alt_n)|\ge(1-o(1))\,|\Alt_n|^{\rho}=|\Alt_n|^{\rho-o(1)}$, which is (i) with $\alpha=\rho$.

For (ii), let $\Lambda$ be such that $K<\Lambda\le\N_A(K)$ and $p:=[\Lambda:K]$ is prime, and let $X\in\cE(\Alt_n,p)$
with $n\ge7$. Then $\Aut(\Alt_n)=\Sym_n$ and $\Out(\Alt_n)\cong C_2$, and so either $X\cong\Alt_n\times C_p$, or $p=2$ and
$X\cong\Sym_n$. In the latter case, the first part of the lemma, applied to $\Lambda$, gives $|\Hom(\Lambda,X)|\le(n!)^{\rho-\frac12+o(1)}$. In the
former case, we have
\[
\bigl|\Hom(\Lambda,\Alt_n\times C_p)\bigr|\;=\;\bigl|\Hom(\Lambda,\Alt_n)\bigr|\cdot\bigl|\Hom(\Lambda,C_p)\bigr|
\;\le\;\bigl|\Hom(\Lambda,\Sym_n)\bigr|\cdot p^{d},
\]
where $d$ is the size of a fixed finite generating set of $\Lambda$ (note that $\Lambda$ is finitely generated, since it
contains the finitely generated group $K$ as a subgroup of finite index). As $p^{d}$ does not depend on $n$, we again obtain
$|\Hom(\Lambda,X)|\le(n!)^{\rho-\frac12+o(1)}$. Finally, $|\Alt_n|=n!/2$, so that $(n!)^{\gamma+o(1)}=|\Alt_n|^{\gamma+o(1)}$
for every real $\gamma$, and (ii) holds with $\beta=\rho-\frac12$. This completes the proof.
\end{proof}

\begin{lemma}
\label{lem:graphA013}
With the definitions above, the triple $(A,\FF,\FFo)$ satisfies conditions \textup{(A0)}, \textup{(A1)} and \textup{(A3)}.
\end{lemma}

\begin{proof}
For (A0), let $K\in\FFo$ and let $L\le K$ be of finite index. Then $L$ is torsion-free, being a subgroup of
a torsion-free group; it is discrete, its vertex-stabilisers being contained in those of $K$; and it is
cocompact, since $[K:L]<\infty$ and $K$ is cocompact. Hence $L\in\FFo$. Similarly, for every $x\in A$ the
conjugate $K^{x}$ is discrete, cocompact and torsion-free, and hence $K^{x}\in\FFo$.

For (A1), let $K\in\FFo$ and put $\Gamma:=\N_A(K)$. As was observed above, $K$ acts freely on $\cT$ with
finite quotient, so that $\cT$ is the universal covering tree of the finite graph $\cT/K$ and
\[
\Gamma/K\;\cong\;\Aut(\cT/K) .
\]
The group on the right is finite, whence $[\Gamma:K]<\infty$. Since a group containing a discrete cocompact
subgroup of finite index is itself discrete and cocompact, we conclude that $\Gamma\in\FF$.

Finally, by Lemma~\ref{lem:graphupper}, the triple $(A,\FF,\FFo)$ satisfies condition (A3$'$) with
$\Sfam=\{\Alt_n\}_{n\ge5}$, and since it also satisfies (A1), condition (A3) follows from Lemma~\ref{lem:A3suff}.
\end{proof}

We can now state the main result of this section. Part~(i) answers the first part of Question~\ref{q:graphs}
in the affirmative for graphs of minimum valency at least $2$ other than cycles, and part~(ii) answers the second part under the assumption that the vertex-stabilisers of
the covers of $Y$ along which $H$ lifts are bounded.

\begin{theorem}
\label{thm:graphs}
Let $Y$ be a finite connected graph of minimum valency at least $2$ which is not a cycle, and let
$H\le\Aut(Y)$. Then the following hold.
\begin{enumerate}
\item[\emph{(i)}] For every sufficiently large integer $n$, there exists a finite connected regular covering
projection $\wp\colon\tY\to Y$ with deck group isomorphic to $(\Alt_n)^{|H|}$ such that $H$ is the largest
subgroup of $\Aut(Y)$ that lifts along $\wp$.
\item[\emph{(ii)}] Suppose, in addition, that there is a constant $c$ such that
\begin{equation}
\label{eqn:graphhyp}
\bigl|\Aut(\tY)_{\tilde v}\bigr|\;\le\;c
\end{equation}
for every finite connected regular covering projection $\tY\to Y$ along which $H$ lifts and every vertex
$\tilde v$ of $\tY$. Then, for every sufficiently large integer $n$, the covering projection $\wp$ in
\emph{(i)} can be chosen so that, moreover, $\Aut(\tY)$ is the lift of $H$ along $\wp$.
\end{enumerate}
\end{theorem}

\begin{proof}
Let $\wp_K\colon\cT\to Y$ be the universal covering projection and let $K$ be its deck group. Then $\cT$ is a tree
of minimum valency at least $2$ and of finite maximum valency at least $3$, and $K\in\FFo$. We identify $Y$
with $\cT/K$, and we let $G$ and $B$ be the lifts of $H$ and of $\Aut(Y)$ along $\wp_K$, respectively. As
explained at the beginning of this section, $G\in\FF$ and
\[
K\;\trianglelefteq\;G\;\le\;B\;=\;\N_A(K),\qquad G/K\cong H,\qquad B/K\cong\Aut(Y).
\]
Recall also that, if $L\in\FFo$ is a normal subgroup of $K$ of finite index, then $\wp_{K/L}\colon\cT/L\to Y$ is a
finite connected regular covering projection with deck group $K/L$, and $\Aut(\cT/L)\cong\N_A(L)/L$. Since a
subgroup $\Gamma/K$ of $\Aut(Y)$, where $K\le\Gamma\le B$, lifts along $\wp_{K/L}$ if and only if
$L\trianglelefteq\Gamma$, the largest subgroup of $\Aut(Y)$ that lifts along $\wp_{K/L}$ is $\N_B(L)/K$.

By Lemma~\ref{lem:graphA013}, the triple $(A,\FF,\FFo)$ satisfies (A0), (A1) and (A3). Moreover, (A3) was
obtained from (A3$'$) by Lemma~\ref{lem:A3suff}, and (A3$'$) holds with $K_0=K$ by
Lemma~\ref{lem:graphupper}; we may thus take $K_0=K$ in the proof of Theorem~\ref{thm:abstract}.
Therefore, Theorem~\ref{thm:abstract}, in the form of Remark~\ref{rem:abstractabundance}, shows that, for every
sufficiently large $n$, there is $L\in\FFo$ of finite index in $K$ such that
\[
\N_B(L)\;=\;G \qquad\text{and}\qquad K/L\;\cong\;(\Alt_n)^{t},\quad t=[G:K]=|H| .
\]
In particular, $L\trianglelefteq G$. Let $\tY:=\cT/L$ and $\wp:=\wp_{K/L}$. Then $\wp\colon\tY\to Y$ is a finite
connected regular covering projection with deck group $K/L\cong(\Alt_n)^{|H|}$, and, by the first paragraph of
the proof, the largest subgroup of $\Aut(Y)$ that lifts along $\wp$ is $\N_B(L)/K=G/K=H$. This proves (i).

To prove (ii), we first show that \eqref{eqn:graphhyp} implies condition (A2) for the pair $(G,K)$, with
$q:=c\,|\V(Y)|$. Let $L'\in\FFo$ with $L'\trianglelefteq G$ and $[K:L']<\infty$, let $\tY':=\cT/L'$, and let
$\tilde v$ be a vertex of $\tY'$. As $L'\trianglelefteq G$, the group $H$ lifts along $\wp_{K/L'}$, and so
$|\Aut(\tY')_{\tilde v}|\le c$ by \eqref{eqn:graphhyp}. The deck group $K/L'$ acts semiregularly on $\V(\tY')$
with $|\V(Y)|$ orbits, and hence $|\V(\tY')|=|K/L'|\cdot|\V(Y)|$. Since $K\le G\le\N_A(L')$ and
$\Aut(\tY')\cong\N_A(L')/L'$, it follows that
\[
\bigl[\N_A(L'):K\bigr]\;=\;\frac{|\Aut(\tY')|}{|K/L'|}
\;=\;\frac{\bigl|\Aut(\tY')_{\tilde v}\bigr|\cdot\bigl|\tilde v^{\Aut(\tY')}\bigr|}{|K/L'|}
\;\le\;\frac{c\,|\V(\tY')|}{|K/L'|}\;=\;c\,|\V(Y)| ,
\]
as claimed. Hence, by Theorem~\ref{thm:abstract}, again in the form of Remark~\ref{rem:abstractabundance}, for
every sufficiently large $n$ the subgroup $L$ in the proof of (i) can be chosen so that, moreover, $\N_A(L)=G$. Then $\Aut(\tY)\cong\N_A(L)/L=G/L$ is the lift of $H$
along $\wp$, which proves (ii).
\end{proof}

\begin{remark}
\label{rem:graphrestrictive}
Part~(ii) of Theorem~\ref{thm:graphs} contains~\cite[Thm.~9]{PotocnikSpiga}. To see this, recall the
terminology of that paper. A graph $Y$ is \emph{$H$-arc-transitive} if $H\le\Aut(Y)$ is transitive on the arcs
of $Y$, and $H_v^{Y(v)}$ denotes the permutation group induced by the vertex-stabiliser $H_v$ on the
neighbourhood $Y(v)$ of $v$. A transitive permutation group $\Pi$ on a set $\Omega$ is \emph{strongly
graph-restrictive} if there is a constant $c_*(\Pi)$ such that $|\Xi_v|\le c_*(\Pi)$ for every finite connected
$\Xi$-arc-transitive graph $Y$ with $\Pi\le\Xi_v^{Y(v)}\le\Sym(\Omega)$ (see~\cite[\S4]{PotocnikSpiga}). Every
$2$-transitive group, and every primitive group of prime degree, is strongly graph-restrictive
(see~\cite[\S4]{PotocnikSpiga} and the references therein).

Now let $Y$ be a finite connected $H$-arc-transitive graph of valency at least $3$ such that $H_v^{Y(v)}$ is
strongly graph-restrictive. Then $Y$ has minimum valency at least $2$ and is not a cycle. Let $\tY\to Y$ be a
finite connected regular covering projection along which $H$ lifts. The lift of $H$ is transitive on the arcs of
$\tY$ and induces on the neighbourhood of a vertex a permutation group isomorphic to $H_v^{Y(v)}$. Hence $\tY$
is $\Aut(\tY)$-arc-transitive with $H_v^{Y(v)}\le\Aut(\tY)_{\tilde v}^{\tY(\tilde v)}$, and strong
graph-restrictiveness gives $|\Aut(\tY)_{\tilde v}|\le c_*(H_v^{Y(v)})$. Therefore \eqref{eqn:graphhyp} holds with
$c=c_*(H_v^{Y(v)})$, and part~(ii) of Theorem~\ref{thm:graphs} yields~\cite[Thm.~9]{PotocnikSpiga}, together with the
additional information that the deck group may be taken to be $(\Alt_n)^{|H|}$ for every sufficiently large $n$.
\end{remark}

\section{Permutational categories}
\label{sec:permcat}

In this section, we apply part~(i) of Theorem~\ref{thm:graphs} to the permutational categories of
Jones~\cite{JonesCombCat} whose parent group is virtually free. These include the categories of all maps,
of all hypermaps and of all dessins d'enfants.

\subsection{Background}

We follow Jones~\cite{JonesCombCat}. A category $\mathfrak{C}$ is called \emph{permutational}, with
\emph{parent group} $A$, if it is equivalent to the category of permutation representations of $A$. In such
a category, the connected objects correspond to the conjugacy classes of subgroups $M\le A$. The object
$\cO_M$ determined by $M$ has as its set of flags the coset space $A/M$, on which $A$ acts by left
multiplication, and morphisms correspond to $A$-equivariant maps. The automorphism group of $\cO_M$ is the
centraliser of the image of $A$ in the symmetric group $\Sym(A/M)$ on the set $A/M$; it acts semiregularly, and
\begin{equation}
\label{eqn:permaut}
\Aut(\cO_M)\;\cong\;\N_A(M)/M .
\end{equation}
The object $\cO_M$ is finite precisely when $[A:M]$ is finite, and it is \emph{regular} precisely when
$M\norml A$. By \eqref{eqn:permaut}, $\N_A(M)$ is the symmetry type of $\cO_M$ in the sense of
Section~\ref{sec:intro}, and Question~\ref{q:general} asks which subgroups of $A$ arise in this way.

The examples given in~\cite[\S2]{JonesCombCat} include the category of all maps on surfaces, with parent
group $\langle R_0,R_1,R_2\mid R_i^2, (R_0R_2)^2\rangle\cong V_4*C_2$ acting on flags; the category of all
hypermaps, with parent group $\langle R_0,R_1,R_2\mid R_i^2\rangle\cong C_2*C_2*C_2$; the categories of maps
and hypermaps of type dividing a prescribed one, with the corresponding extended triangle group as parent group; the
oriented versions of all of these, with the orientation-preserving subgroup of index $2$ as parent group;
and the category of unbranched coverings of a fixed, sufficiently nice, topological space $Z$, with parent
group $\pi_1(Z)$. Grothendieck's dessins d'enfants are the finite objects of the last category for $Z$ a
sphere with three punctures, so that the parent group is the free group $F_2$.
For an object $\cO_M$ to be an actual map or hypermap on a surface without singular points, it suffices that $M$
be torsion-free.

\subsection{Virtually free parent groups}

We now prove Theorem~\ref{thm:vfreeintro}, which may be viewed as an analogue of Theorem~\ref{thm:main}. Recall
that it states the following: if $A$ is a finitely generated virtually free group which is not virtually cyclic
and has no non-trivial finite normal subgroup, $G$ is a subgroup of finite index in $A$, and $K\le G$ is a
torsion-free subgroup of finite index, then $K$ contains a subgroup $L$ of finite index such that $\N_A(L)=G$.

\begin{proof}[Proof of Theorem~\ref{thm:vfreeintro}]
By a theorem of Karrass, Pietrowski and Solitar~\cite[Thm.~1]{KPS73}, a finitely generated
virtually free group is an HNN group
\[
\bigl\langle\, t_1,\dots,t_n,P \;\bigm|\; \text{the relations of } P,\ \ t_i\,u\,t_i^{-1}=\varphi_i(u)\ \ \text{for } u\in U_i,\ 1\le i\le n\,\bigr\rangle ,
\]
where $P$ is a tree product of finitely many finite groups, each of the associated subgroups $U_i$ and $V_i$
is contained in one of these finite groups, and $\varphi_i\colon U_i\to V_i$ is an isomorphism. This is precisely the presentation of the fundamental group of a finite
graph of finite groups given in~\cite[\S I.5.1]{Serre}. Indeed, the underlying graph is obtained from the tree
underlying the tree product $P$, whose edges carry the amalgamated subgroups, by adding, for each $i$, an edge
joining a vertex whose group contains $U_i$ to a vertex whose group contains $V_i$ (possibly a loop), with
edge group $U_i$, embedded into the two vertex groups by the inclusion and by $\varphi_i$; the letter $t_i$ is then the generator corresponding to this edge.
Let us write $A$ in this way.
By Bass--Serre theory (see~\cite[\S I.5.3, Thm.~12]{Serre}), $A$ then acts on the associated Bass--Serre tree with finitely
many orbits on vertices, and the vertex-stabilisers are conjugates of the vertex groups, and hence finite. Let
$\cT$ be the minimal invariant subtree of the Bass--Serre tree, so that $A$ acts on $\cT$ with finite
vertex-stabilisers and finitely many orbits on vertices.
The action is faithful, since its kernel is a finite normal subgroup of $A$,
and $\cT$ has no vertices of valency $1$, by minimality and because $A$ is not virtually cyclic. We may thus
view $A$ as a discrete cocompact subgroup of $\Aut(\cT)$.

Let $K_1:=\Core_A(K)$. Then $K_1$ is a torsion-free normal subgroup of finite index in $A$, and
$K_1\le K\le G$. Since the vertex-stabilisers of $A$ are finite, $K_1$ acts freely on $\cT$ (see
Section~\ref{sec:graphs}), and is therefore free by~\cite[\S I.3.3, Thm.~4]{Serre}; as $A$ is not virtually
cyclic, its rank $\rho$ is at least $2$. Hence $Y:=\cT/K_1$ is a finite connected graph of minimum valency at
least $2$ and Betti number $\rho\ge2$, so that $Y$ is not a cycle, and $\cT\to Y$ is the universal covering
projection of $Y$, with deck group $K_1$. Let $B:=\N_{\Aut(\cT)}(K_1)$, so that $B/K_1\cong\Aut(Y)$. As
$K_1\norml A$, we have $G\le A\le B$, and $H:=G/K_1$ is a subgroup of $\Aut(Y)$ whose lift along $\cT\to Y$
is $G$.

By part~(i) of Theorem~\ref{thm:graphs}, there is a finite connected regular covering projection
$\tY\to Y$ such that $H$ is the largest subgroup of $\Aut(Y)$ that lifts along it. As explained in
Section~\ref{sec:graphs}, we have $\tY=\cT/L$ for some normal subgroup $L$ of finite index in $K_1$, and the
largest subgroup of $\Aut(Y)$ that lifts along $\tY\to Y$ is $\N_B(L)/K_1$. Therefore $\N_B(L)=G$, and since
$A\le B$, we obtain
\[
\N_A(L)\;=\;A\cap\N_B(L)\;=\;A\cap G\;=\;G .
\]
Finally, $L\le K_1\le K$, and $L$ has finite index in $K$. This completes the proof.
\end{proof}

Note that the proof gives a little more. By part~(i) of Theorem~\ref{thm:graphs}, for every sufficiently
large $n$ the subgroup $L$ can be chosen so that $K_1/L\cong(\Alt_n)^{[G:K_1]}$. Conversely, part~(i) of
Theorem~\ref{thm:graphs}, apart from the description of the deck group, can be recovered from
Theorem~\ref{thm:vfreeintro} by applying it to the group $B=\N_{\Aut(\cT)}(K)$ of Section~\ref{sec:graphs}. This
group is finitely generated, virtually free and not virtually cyclic, and it has no non-trivial finite
normal subgroup (such a subgroup would fix a non-empty $B$-invariant subtree of the barycentric subdivision
of $\cT$, which must be the whole tree, since $\cT$ has no vertices of valency $1$ and $B$ acts on it with
finitely many orbits).

We remark that Theorem~\ref{thm:vfreeintro} could also be derived from the results of~\cite{PotocnikSpiga},
combined with the fact that the automorphism group of a finite connected graph of minimum valency at least $2$
which is not a cycle acts faithfully on its first homology group (see~\cite[Prop.~5]{EKMN} for simple graphs,
and~\cite[Lemma~3.2]{Lekse} in general); such a generalisation of~\cite{PotocnikSpiga} to group actions on
trees is stated in~\cite[Remark~3.5]{Lekse}. In that case, the subgroup $L$ can be chosen so that $K_1/L$ is a $p$-group, and in particular soluble, in contrast with
the quotient $(\Alt_n)^{[G:K_1]}$ obtained above.

\subsection{Consequences for maps, hypermaps and dessins}

Each of the groups appearing below is finitely generated, virtually free and not virtually cyclic, and has
no non-trivial finite normal subgroup, the last because a free product of two non-trivial groups other
than $C_2*C_2$ has no non-trivial finite normal subgroup. In view of \eqref{eqn:permaut},
Theorem~\ref{thm:vfreeintro} therefore gives the following.

\begin{corollary}
\label{cor:allhypermaps}
\begin{enumerate}
\item[\emph{(i)}] Every subgroup of finite index in $\langle R_0,R_1,R_2\mid R_0^2,R_1^2,R_2^2\rangle\cong
C_2*C_2*C_2$ is the symmetry type of a finite hypermap.
\item[\emph{(ii)}] Every subgroup of finite index in
$\langle R_0,R_1,R_2\mid R_0^2,R_1^2,R_2^2,(R_0R_2)^2\rangle\cong V_4*C_2$ is the symmetry type of a finite
map.
\item[\emph{(iii)}] Every subgroup of finite index in the free group $F_2$ is the symmetry type of a dessin
d'enfant, and every subgroup of finite index in $\PSL_2(\ZZ)\cong C_2*C_3$ is the symmetry type of a finite
oriented trivalent map.
\end{enumerate}
\end{corollary}

Part~(ii) is, in essence, the rank-$3$ case of a recent result of Lekše~\cite[Thm.~1.2]{Lekse}, who proved that
every finite premaniplex of rank $3$ or $4$ is the symmetry type graph of a finite maniplex; more generally,
\cite[Thm.~3.4]{Lekse} prescribes the full automorphism group of a finite regular cover of a given finite
premaniplex of rank $3$ or $4$. The construction there passes through an intermediate maniplex, the last step being a cover with a $p$-group as deck group.

Part~(i) is the analogue of Corollary~\ref{cor:hypermap} for the category of all hypermaps, with no
restriction to a single hyperbolic type $(k,\ell,m)$. The two statements are different. In
Corollary~\ref{cor:hypermap} the covering hypermap has the same type as the given one, whereas here no
control over the type is retained. Note also that none of the parent groups occurring here is an NEC group in
our sense. Indeed, they are virtually free, whereas every NEC group contains the fundamental group of a closed
orientable surface of genus at least $2$ as a subgroup of finite index. (For instance, $C_2*C_2*C_2$ is the
extended triangle group of the ideal triangle, whose quotient space is not compact.) Hence these statements do
not follow from Theorem~\ref{thm:main}.
\bigskip

\noindent\textbf{Acknowledgements.}
This work was financially supported by the Slovenian Research and Innovation Agency ARIS, grant no. P1-0294.
The use of AI tools in the preparation of this paper is described in Section~\ref{ssec:AI}.
The author is also grateful to Gareth Jones, Marston Conder, and Franc Forstneri\v{c} for many valuable comments.

\end{document}